\documentclass[pdflatex]{sn-jnl}
\usepackage[numbers,sort&compress]{natbib}

\usepackage{graphicx}
\usepackage{multirow}
\usepackage{amsmath,amssymb,amsfonts}
\usepackage{amsthm}
\usepackage{mathrsfs}
\usepackage[title]{appendix}
\usepackage{xcolor}
\usepackage{textcomp}
\usepackage{manyfoot}
\usepackage{booktabs}
\usepackage{algorithm}
\usepackage{algorithmicx}
\usepackage{algpseudocode}
\usepackage{listings}

\theoremstyle{thmstyleone}
\newtheorem{theorem}{Theorem}[section]
\newtheorem{proposition}{Proposition}[section]
\newtheorem{corollary}{Corollary}[section]
\newtheorem{lemma}{Lemma}[section]
\newtheorem{remark}{Remark}[section]

\newcommand{\Ric}{\operatorname{Ric}}
\newcommand{\Lop}{\mathcal{L}}
\newcommand{\vol}{\operatorname{Vol}}

\allowdisplaybreaks
\makeatletter
\renewcommand{\keywords}[1]{\ifx#1\empty\else\def\@keywords{\par\addvspace{10pt}{\keywordfont{\bfseries\keywordname.} #1\par}}\fi}
\renewcommand{\keywordhead}[1]{\par\addvspace{10pt}{{\keywordfont\bfseries#1.\ }}}
\makeatother
\newcounter{coefficientcondition}
\renewcommand{\thecoefficientcondition}{A\arabic{coefficientcondition}}
\newcommand{\coefficientcondition}[1]{\par\medskip\noindent\refstepcounter{coefficientcondition}\label{#1}\textnormal{(\thecoefficientcondition)}\ }
\newcounter{coefficientsubcondition}[coefficientcondition]
\renewcommand{\thecoefficientsubcondition}{\thecoefficientcondition.\arabic{coefficientsubcondition}}
\newcommand{\coefficientsubcondition}[1]{\refstepcounter{coefficientsubcondition}\item[\textnormal{(\thecoefficientsubcondition)}]\label{#1}}
\newcounter{sourcecondition}
\renewcommand{\thesourcecondition}{C\arabic{sourcecondition}}
\newcommand{\sourcecondition}[1]{\par\medskip\noindent\refstepcounter{sourcecondition}\label{#1}\textnormal{(\thesourcecondition)}\ }
\newcounter{sourcesubcondition}[sourcecondition]
\renewcommand{\thesourcesubcondition}{\thesourcecondition.\arabic{sourcesubcondition}}
\newcommand{\sourcesubcondition}[1]{\refstepcounter{sourcesubcondition}\item[\textnormal{(\thesourcesubcondition)}]\label{#1}}
\newcounter{propositioncondition}
\renewcommand{\thepropositioncondition}{P\arabic{propositioncondition}}
\newcommand{\propositioncondition}[1]{\refstepcounter{propositioncondition}\item[\textnormal{(\thepropositioncondition)}]\label{#1}}

\title{Gradient estimates and Liouville theorems for porous medium equations with a variable-coefficient power source term}
\author*[1]{Bin Shen}\email{shenbin@seu.edu.cn}
\author[1]{Xin Wang}\email{220251964@seu.edu.cn}
\author[2,3,4]{Youde Wang}\email{wyd@math.ac.cn}
\affil[1]{School of Mathematics, Southeast University, Nanjing, 211189, Jiangsu, China}
\affil[2]{School of Mathematics and Information Sciences, Guangzhou University, Guangzhou 510000, Guangdong, China}
\affil[3]{Hua Loo-Keng Key Laboratory of Mathematics, Institute of Mathematics, Academy of Mathematics and Systems Science, Chinese Academy of Sciences, Beijing 100190, China}
\affil[4]{School of Mathematical Sciences, University of Chinese Academy of Sciences, Beijing 100049, China}
\date{}

\abstract{We study the porous medium equation
\(u_t-\Delta u^m=a(x,t)u^q\), \(m>1\), on an \(n\)-dimensional
complete Riemannian manifold with Ricci curvature bounded below.
By choosing two parameters in the differential quantity, we obtain
explicit sufficient conditions on \(n,m,q\) for fixed-sign and
sign-changing source terms.
Under these parameter conditions and suitable assumptions on \(a\),
we apply Moser iteration to establish local differential gradient
estimates for positive weak solutions bounded above and away from zero.
As applications, we obtain Liouville-type nonexistence theorems for a
class of positive ancient and eternal solutions on manifolds with
nonnegative Ricci curvature, including equations with sign-changing
source terms, together with elliptic analogues.}

\begin{document}
\maketitle

\section{Introduction}
\label{sec:intro}
Gradient estimates are useful tools for studying nonlinear parabolic equations.
D.~G.~Aronson and P.~B\'enilan \cite{AronsonBenilan1979} established
a basic differential estimate for positive solutions to the
standard porous medium equation (PME) on \(\mathbb R^n\),
\[
 u_t=\Delta u^m,\qquad m>1.
\]
For
\begin{equation}\label{eq:v}
 v=\frac{m}{m-1}u^{m-1},
\end{equation}
their estimate reads
\[
 \Delta v\geq-\frac{n}{n(m-1)+2}\frac1t.
\]
P.~Li and S.-T.~Yau \cite{LiYau1986} established differential Harnack
inequalities for linear parabolic equations on complete manifolds.
P.~Lu, L.~Ni, J.-L.~V\'azquez and C.~Villani \cite{LuNiVazquezVillani2009}
developed local Aronson--B\'enilan and Li--Yau type estimates for
the PME under a lower Ricci curvature bound.
G.~Huang, Z.~Huang and H.~Li \cite{HuangHuangLi2013} improved
the PME estimates of Lu, Ni, V\'azquez and Villani and derived
Harnack inequalities.
S.~Huang and B.~Shen \cite{HuangShen2026} refined Li--Yau type
estimates for the PME and fast diffusion equations.

Moser iteration has also been used to study gradient estimates and
Liouville theorems for nonlinear elliptic and parabolic equations.
Huang and Shen \cite{MR4887175} introduced a Moser iteration
approach to local gradient estimates for the PME on complete
Riemannian manifolds.
For equations with source terms,
Y.~Wang and G.~Wei \cite{MR4559367} applied Moser iteration to
the semilinear elliptic equation \(\Delta w+a(x)w^{p+1}=0\)
and obtained Liouville-type results on complete Riemannian manifolds.
J.~He, Y.~Wang and G.~Wei \cite{MR4703505} and
Y.~Wang and L.~Zhang \cite{WangZhang2026} established gradient
estimates for \(\Delta_p w+aw^q=0\), \(p>1\),
where \(\Delta_p w=\operatorname{div}(|\nabla w|^{p-2}\nabla w)\).
For two power terms, J.~He, Y.~Ma and Y.~Wang \cite{MR4878821}
used Nash--Moser iteration to obtain logarithmic gradient estimates for
\(\Delta_p w+bw^q+cw^r=0\).
C.~Jin, Y.~Wang and F.~Zeng \cite{MR5077823} used Nash--Moser
iteration to derive logarithmic gradient estimates for
\(\Delta_f w^\tau+\lambda w=0\), \(\tau>0\),
on smooth metric measure spaces, where
\(\Delta_f=\Delta-\langle\nabla f,\nabla\cdot\rangle\)
is the weighted Laplacian and \(\lambda\) is constant.
For the parabolic equation \(u_t-\Delta u=a(x,t)u^q\),
C.~Song and J.~Wu \cite{SongWu2026} obtained gradient estimates
by Nash--Moser iteration, treating both fixed-sign and sign-changing
source terms.

Gradient estimates have also been developed for porous medium equations
with source terms.
S.~Dipierro, Z.~Gao and E.~Valdinoci \cite{DipierroGaoValdinoci2021}
proved gradient estimates for nonlinear parabolic equations with
source terms on complete manifolds.
Y.-Z.~Wang and X.~Wang \cite{WangWang2022} established global
Li--Yau type gradient estimates and Harnack inequalities for
\(u_t=\Delta_p(u^\gamma)+cu^q\) on closed Riemannian manifolds
with nonnegative Ricci curvature, where \(c\) is constant.
Taking \(p=2\) and \(\gamma>1\) gives the PME with a constant
power source coefficient.
X.~Li, C.~Duan, C.~Jin and F.~Zeng \cite{LiDuanJinZeng2024} obtained local
Hamilton-type estimates for \(u_t=\Delta_V u^p+au\log u+bu\),
where \(p,a,b\) are constants and
\(\Delta_V=\Delta+\langle V,\nabla\cdot\rangle\) for a smooth
vector field \(V\).
A.~Taheri and V.~Vahidifar studied slow diffusion equations of the form
\(u_t-\Delta_f u^m=\mathcal N(t,x,u)\), \(m>1\),
with general nonlinear source terms on smooth metric measure spaces,
obtaining Li--Yau and weighted
Aronson--B\'enilan estimates and Harnack inequalities
\cite{TaheriVahidifar2025LY,MR5032506}, as well as
Hamilton--Souplet--Zhang estimates and Liouville-type results
for ancient solutions \cite{TaheriVahidifar2026HSZ}.
The Li--Yau and weighted Aronson--B\'enilan estimates include suprema of positive parts of expressions
involving the source and its derivatives
\cite{TaheriVahidifar2025LY,MR5032506}.

Motivated by the PME iteration method of Huang and Shen
\cite{MR4887175} and the treatment
of source terms by Song and Wu \cite{SongWu2026}, we apply
Moser iteration to the PME with a power source,
\begin{equation}\label{eq:main-source}
 u_t-\Delta u^m=a(x,t)u^q,\qquad m>1,
\end{equation}
on a complete Riemannian manifold \((M^n,g)\), \(n\geq1\),
with \(\Ric\geq-Kg\) and \(K\geq0\).
Here \(q\in\mathbb R\), \(a\in C^{2,1}(M\times I)\), and
\(I\) is a time interval.
If we set \(\mathcal N(t,x,u)=a(x,t)u^q\) in the general-source
framework of \cite{TaheriVahidifar2025LY,MR5032506}, the
positive-part suprema may still be nonzero in their estimates,
so passing to a global ancient-solution limit does not by itself
eliminate the source-dependent terms.
Comparisons for power sources with constant coefficients are given in
Remarks~\ref{rem:constant-source-comparison} and~\ref{rem:li-yau-source-comparison}.
To address this potential issue, we obtain explicit ranges of the
parameters \(n,m,q\) through separate discussions
for fixed-sign and sign-changing
source terms.
Under the respective conditions on \(n,m,q\) and the sign of
the source term, together with positive lower and finite upper bounds
on \(v\), we obtain local gradient estimates for positive solutions to
\eqref{eq:main-source} (cf.\ Theorems~\ref{thm:intro-fixed-sign-local}
and~\ref{thm:intro-changing-sign-local}).
As applications, we derive the nonexistence and Liouville conclusions
in Corollaries~\ref{cor:intro-liouville}
and~\ref{cor:variable-liouville}.

To state our main results, we introduce the notations and assumptions
used in both local estimates. For \(R,T>0\), denote
\begin{equation}\label{eq:space-time-domains}
B_R=B(o,R),\qquad Q_{R,T}=B_R\times(t_0-T,t_0].
\end{equation}
For \(0<\tau<\tau'<1\), set
\[
I_\tau=(t_0-\tau R^2,t_0],
\]
and
\begin{equation}\label{eq:effective-dimension}
N=\begin{cases}n,&n\geq3,\\3,&n\leq2.\end{cases}
\end{equation}
For the solution \(u\) in each of the following theorems, assume
\begin{equation}\label{eq:intro-common-assumptions}
 0<v_{*,R}\leq v\leq v_R^*\quad\text{on }Q_{2R,R^2},
\end{equation}
where \(v_{*,R},v_R^*>0\) are bounds on \(Q_{2R,R^2}\) that may depend on \(R\).
For a solution on \(M\times J\), where \(J\) is a time interval, denote
\begin{equation}\label{eq:global-v-bounds}
 v_* = \inf_{(x,t)\in M\times J}v(x,t),\qquad
 v^* = \sup_{(x,t)\in M\times J}v(x,t).
\end{equation}
If \(0<v_*\leq v^*<\infty\), we may choose
\(v_{*,R}=v_*\) and \(v_R^*=v^*\) on every
\(Q_{2R,R^2}\subset M\times J\).
We impose the following conditions on \(a(x,t)\) and the parameters \(n,m,q\).
We also denote \(Q_\tau=B(o,2R)\times I_\tau\).

\par\medskip\noindent\textbf{Conditions on the coefficient.}
For \(0<\lambda<1\) and
\(\delta=\frac{\lambda}{m+q-1}\ne0\), the expression
\(R_{\lambda,\delta}[a]\) in \eqref{eq:R} becomes
\begin{equation}\label{eq:combined-coefficient-operator}
 R_{\lambda,\delta}[a]
 =(m-1)v\Delta a+
 \left(\frac{m+q-1}{\lambda}-1\right)a_t.
\end{equation}
\coefficientcondition{eq:intro-fixed-coefficient-assumptions}
\(|\nabla a|^2\leq K_1a^2\), \(|\Delta a|\leq K_1|a|\), and
\(|a_t|\leq K_1|a|\), for a constant \(K_1\geq0\).
\coefficientcondition{eq:combined-coefficient-condition}
There exists a constant \(K_2\geq0\) such that, at each point of the
domain, one of the following conditions holds.
\begin{list}{}{\setlength{\leftmargin}{4em}\setlength{\labelwidth}{3em}%
\setlength{\labelsep}{0.5em}}
\coefficientsubcondition{cond:coefficient-both-nonnegative} \(\Delta a\geq0\) and \(a_t\geq0\).
\coefficientsubcondition{cond:coefficient-negative-time} \(\Delta a\geq0\), \(a_t<0\), and
\(-a_t\leq K_2|a|\).
\coefficientsubcondition{cond:coefficient-negative-laplacian} \(\Delta a<0\), \(a_t\geq0\), and
\(-\Delta a\leq K_2|a|\).
\coefficientsubcondition{cond:coefficient-both-negative} \(\Delta a<0\), \(a_t<0\), and
\(-\Delta a-a_t\leq K_2|a|\).
\end{list}
\par\medskip
Condition \eqref{eq:combined-coefficient-condition} imposes no bound on
\(\nabla a\) and is independent of \(\lambda\) and the solution.
The signs of \(\Delta a\) and \(a_t\) may vary across the domain,
with the same constant \(K_2\) used throughout.
If \(\Delta a\geq0\) and \(a_t\geq0\) throughout the domain,
we may take \(K_2=0\).

\par\medskip\noindent\textbf{Conditions on the parameters.}
Throughout these conditions, \(n\geq1\) is an integer and \(m>1\).
For \(q>1\), denote
\[
\begin{aligned}
 F(\lambda)={}&2(m+2q-3)\lambda^2+n(m-1)(m-q)\\
 &-\bigl[2(q-1)(m+q)+2(m-1)
       -n(m-1)(2q-m-1)\bigr]\lambda.
\end{aligned}
\]

For \(q>m\), let \(\lambda_0=\frac{q-m}{2q-m-1}\).
The functions \(D,J\) and \(U\) are given by
\[
\begin{aligned}
D(\lambda)&=(q-1)(m+q-1)+2(m-1)(1-\lambda),\\
J(\lambda)&=q(q-m)(m+q-2)
 +(m-1)(q+1)(m+q-2)\lambda
 -(m-1)(m+2q-3)\lambda^2,\\[3pt]
U(\lambda)&=-\frac{n(q-m)^2D(\lambda)^2}{4J(\lambda)}.
\end{aligned}
\]
The associated polynomial \(P\) has the expansion
\[
\begin{aligned}
 P(\lambda)&=-4J(\lambda)F(\lambda)-n(q-m)^2D(\lambda)^2
 =p_4\lambda^4+p_3\lambda^3+p_2\lambda^2+p_1\lambda+p_0,
\end{aligned}
\]
where the coefficients \(p_4,p_3,p_2,p_1\) and \(p_0\) are
\[
\begin{aligned}
 p_4={}&8(m-1)(m+2q-3)^2>0,\\
 p_3={}&4(m-1)(m+2q-3)\bigl\{n(m-1)(2q-m-1)
 -4[q(m+q-1)-1]-2(m-1)\bigr\},\\
 p_2={}&-8q(q-m)(m+q-2)(m+2q-3)\\
 &-4n(m-1)^2\bigl[(q+1)(m+q-2)(2q-m-1)
                      +3(q-m)(q-1)\bigr]\\
 &+8(m-1)(q+1)(m+q-2)[q(m+q-1)-1],\\
 p_1={}&4(q-m)\bigl\{2q(m+q-2)[q(m+q-1)-1]\\
 &\qquad+n(m-1)[2(q-1)(m-1)-q(q-m)(m+q-2)]\bigr\},\\[3pt]
 p_0={}&-n(q-m)^2(q-1)^2(m+q-1)^2<0.
\end{aligned}
\]
Denote \(\kappa=\min\{\kappa_0,\kappa_1\}\), where
\[
\kappa_0=(1-\lambda_0)P'(\lambda_0)+P(\lambda_0)-P(1),\qquad \kappa_1=-(1-\lambda_0)P'(1)-P(\lambda_0)+P(1).
\]
Here \(P'(\lambda)\) denotes the derivative of \(P(\lambda)\) with respect to
\(\lambda\).

We distinguish the following conditions according to the sign of \(Z\).
In the applications to \eqref{eq:main-source}, \(Z=a(x,t)u^{q-1}\),
so \(Z\) has the same sign as \(a(x,t)\).
\sourcecondition{cond:nonnegative-low-q}
\(Z\geq0\), and either \(q\leq1\) or one of the following conditions holds.
\begin{list}{}{\setlength{\leftmargin}{4em}\setlength{\labelwidth}{3em}\setlength{\labelsep}{0.5em}}
\sourcesubcondition{cond:low-q-equal} \(q=m\), and either \(n\leq4\), or
\(n\geq5\) and \(1<m<1+\frac{6}{n-4}\).
\sourcesubcondition{cond:low-q-endpoint} \(1<q<m\), and either \(n\leq2\), or
\(n=3\) and \(\frac{m+1}{2}<q<m\).
\sourcesubcondition{cond:low-q-interior} \(1<q<m\), \(2(q-1)\leq(n-2)(m-1)\), and
\[
\Bigl[\sqrt{n(m-1)(m-q)}+\sqrt{(q-1)[(n-2)(m-1)-2(q-1)]}\Bigr]^2<2(m+2q-3).
\]
\end{list}
\sourcecondition{cond:nonnegative-high-q}
\(Z\geq0\), \(q>m\), and one of the following conditions holds.
\begin{list}{}{\setlength{\leftmargin}{4em}\setlength{\labelwidth}{3em}\setlength{\labelsep}{0.5em}}
\sourcesubcondition{cond:high-q-left} \(1<m<1+\frac{16}{n}\) and
\[
 q<\frac{m+1}{2}+\frac2n+\frac{\sqrt{2n(m-1)+4}}n.
\]
\sourcesubcondition{cond:high-q-right}
\(n(q-m)^2+(n-8)(q-m)+2(n-4)(m-1)<0\).
\sourcesubcondition{cond:high-q-interior} \(P(\lambda_0)\leq0\), \(P(1)\leq0\), and
\[
 \kappa>\bigl(\sqrt{-P(\lambda_0)}+\sqrt{-P(1)}\bigr)^2.
\]
\end{list}
\sourcecondition{cond:nonpositive-source}
\(Z\leq0\) and \(q>1\).
\sourcecondition{cond:sign-independent}
\((n,m,q)\) belongs to one of the ranges in Table~\ref{tab:cancelled-ranges}.
\par\medskip
\begin{center}\begin{minipage}{\linewidth}\centering
\small
\renewcommand{\arraystretch}{1.8}
\begin{tabular}{@{}ccl@{}}
\toprule
\(n\)&\(m\)&\(q\)\\
\midrule
\(1\)&\(m>1\)&
\(m+\dfrac{7-\sqrt{24m+25}}2<q<m+\dfrac{7+\sqrt{24m+25}}2\)\\
\(2\)&\(m>1\)&
\(m+\dfrac{3-\sqrt{8m+1}}2<q<m+\dfrac{3+\sqrt{8m+1}}2\)\\
\(3\)&\(m>1\)&
\(m+\dfrac{5-\sqrt{24m+1}}6<q<m+\dfrac{5+\sqrt{24m+1}}6\)\\
\(4\)&\(m>1\)&\(m<q<m+1\)\\
\(n\geq5\)&\(1<m<1+\dfrac4{n(n-4)}\)&
\(1+\dfrac{(n-2)(m-1)}2\leq q<1+\dfrac{2m}{n-2}\)\\
\bottomrule
\end{tabular}
\refstepcounter{table}\label{tab:cancelled-ranges}
\par\smallskip
Table~\thetable. Parameter ranges in \eqref{cond:sign-independent}.
\end{minipage}\end{center}

We first state the local estimate for source terms of fixed sign.
\begin{theorem}
\label{thm:intro-fixed-sign-local}
Let \((M^n,g)\) be a complete Riemannian manifold with
\(n\geq1\) and \(\Ric\geq-Kg\), where \(K\geq0\).
Assume that \(u\) is a positive weak solution,
in the sense of Section~\ref{subsec:weak-formulation}, to
\(u_t-\Delta u^m=a(x,t)u^q\) on
\(B(o,2R)\times(t_0-R^2,t_0+\varepsilon)\), where
\(m>1\), \(R>0\), \(t_0\in\mathbb R\), and \(\varepsilon>0\).
Assume that \(a\in C^{2,1}(B(o,2R)\times(t_0-R^2,t_0+\varepsilon))\).
Suppose that \eqref{eq:intro-common-assumptions} holds and that \(a\)
satisfies \eqref{eq:intro-fixed-coefficient-assumptions} on \(Q_{2R,R^2}\).
Assume in addition that one of \eqref{cond:nonnegative-low-q},
\eqref{cond:nonnegative-high-q}, and
\eqref{cond:nonpositive-source} holds on \(Q_{2R,R^2}\).

Then there exist \(\lambda\in(0,1)\) and
\(\delta\in\mathbb R\setminus\{0\}\), with \(\delta a\geq0\),
such that, for every \(0<\tau<1\),
\begin{equation}\label{eq:intro-fixed-local}
\begin{aligned}
 &\sup_{B(o,R)\times I_\tau}
 \left\{\frac1{m-1}\left(\lambda\frac{|\nabla v|^2}{v}-\frac{v_t}{v}\right)
 +\delta a(x,t)u^{q-1}\right\}
 \leq C\left(K+K_1+
 \frac{1+\sqrt K R}{(1-\tau)^{3+N}R^2}\right),
\end{aligned}
\end{equation}
where \(C>0\) depends only on \(n,m,q,v_{*,R},v_R^*\).
The constants \(\lambda,\delta\) depend only on \(n,m,q\) and the sign of \(a(x,t)\).
\end{theorem}

Letting \(R\to\infty\) under uniform bounds on \(v\) gives
the following global estimate for ancient solutions.
\begin{corollary}\label{cor:fixed-sign-global}
Let \((M^n,g)\) be a complete Riemannian manifold with
\(n\geq1\) and \(\Ric\geq-Kg\), where \(K\geq0\).
Let \(T_0\in\mathbb R\cup\{+\infty\}\), \(m>1\), and let \(u\) be
a positive smooth solution to \eqref{eq:main-source} on
\(M\times(-\infty,T_0)\), with \(a\in C^{2,1}(M\times(-\infty,T_0))\).
Suppose that \(0<v_*\leq v^*<\infty\), with the bounds defined by
\eqref{eq:global-v-bounds} for \(J=(-\infty,T_0)\).
Assume that \eqref{eq:intro-fixed-coefficient-assumptions}, with a
constant \(K_1\geq0\), and one of \eqref{cond:nonnegative-low-q},
\eqref{cond:nonnegative-high-q}, and \eqref{cond:nonpositive-source}
hold on \(M\times(-\infty,T_0)\).
Then there exist \(\lambda\in(0,1)\) and \(\delta\ne0\), with
\(\delta a\geq0\), such that
\begin{equation}\label{eq:fixed-sign-global}
\frac1{m-1}\left(\lambda\frac{|\nabla v|^2}{v}-\frac{v_t}{v}\right)
+\delta a(x,t)u^{q-1}\leq C(K+K_1)
\end{equation}
on \(M\times(-\infty,T_0)\).
Here \(C>0\) depends only on \(n,m,q,v_*,v^*\), and
\(\lambda,\delta\) depend only on \(n,m,q\) and the sign of \(a\).
\end{corollary}

\begin{remark}\label{rem:constant-source-comparison}
If \(a(x,t)\equiv a_0\) is constant, then
\eqref{eq:intro-fixed-coefficient-assumptions} holds with \(K_1=0\).
Under the remaining hypotheses of Corollary~\ref{cor:fixed-sign-global},
\eqref{eq:fixed-sign-global} becomes
\begin{equation}\label{eq:constant-source-global}
\frac1{m-1}\left(\lambda\frac{|\nabla v|^2}{v}-\frac{v_t}{v}\right)
+\delta a_0u^{q-1}\leq CK.
\end{equation}
If \(a_0=0\), multiplying \eqref{eq:constant-source-global} by
\(\frac{m-1}{\lambda}\) gives a bound for
\(\frac{|\nabla v|^2}{v}-\alpha\frac{v_t}{v}\), where
\(\alpha=\frac1\lambda>1\). For \(u_t=\Delta u^m\), Huang and Shen
\cite[Corollary~1.2]{MR4887175} assumed \(v_{\min}>0\) and
\(v_{\max}<\infty\) on \(M\times[0,\infty)\) and obtained the bound
\(\varphi_0(t)\) for the same quantity at each \(t>0\) by Moser iteration.
For ancient solutions satisfying \(0<v_*\leq v\leq v^*<\infty\) on
\(M\times(-\infty,T_0)\), \eqref{eq:constant-source-global} gives
the time-independent bound \(\frac{m-1}{\lambda}CK\).

For \(a_0\ne0\), the term \(\delta a_0u^{q-1}\) remains in
\eqref{eq:constant-source-global}, which gives an analogue for
\(u_t-\Delta u^m=a_0u^q\) under the parameter conditions and uniform
bounds in Corollary~\ref{cor:fixed-sign-global}.

\end{remark}

We now state the local estimate when \(a(x,t)\) may change sign.

\begin{theorem}
\label{thm:intro-changing-sign-local}
Let \((M^n,g)\) be a complete Riemannian manifold with
\(n\geq1\) and \(\Ric\geq-Kg\), where \(K\geq0\).
Assume that \(u\) is a positive weak solution,
in the sense of Section~\ref{subsec:weak-formulation}, to
\(u_t-\Delta u^m=a(x,t)u^q\) on
\(B(o,2R)\times(t_0-R^2,t_0+\varepsilon)\), where
\(m>1\), \(R>0\), \(t_0\in\mathbb R\), and \(\varepsilon>0\).
Assume that \(a\in C^{2,1}(B(o,2R)\times(t_0-R^2,t_0+\varepsilon))\).
Suppose that \eqref{eq:intro-common-assumptions} holds and that
\((n,m,q)\) satisfies \eqref{cond:sign-independent}.
Assume that \(a\) satisfies
\eqref{eq:combined-coefficient-condition} on \(Q_{2R,R^2}\).
Then there exists \(\lambda\in(0,1)\), depending only on \(n,m,q\),
such that, for every \(0<\tau<1\),
\begin{equation}\label{eq:intro-changing-local}
\begin{aligned}
 &\sup_{B(o,R)\times I_\tau}
 \left\{\frac1{m-1}\left(\lambda\frac{|\nabla v|^2}{v}-\frac{v_t}{v}\right)
 +\frac{\lambda}{m+q-1}a(x,t)u^{q-1}\right\}\\
 &\qquad
 \leq C\left(K+K_2+
 \frac{1+\sqrt K R}{(1-\tau)^{3+N}R^2}\right),
\end{aligned}
\end{equation}
where \(C>0\) depends only on \(n,m,q,v_{*,R},v_R^*\).
\end{theorem}

Theorem~\ref{thm:intro-changing-sign-local} also gives a global estimate.
\begin{corollary}\label{cor:changing-sign-global}
Let \((M^n,g)\) be a complete Riemannian manifold with
\(n\geq1\) and \(\Ric\geq-Kg\), where \(K\geq0\).
Let \(T_0\in\mathbb R\cup\{+\infty\}\), \(m>1\), and let \(u\) be
a positive smooth solution to \eqref{eq:main-source} on
\(M\times(-\infty,T_0)\), with \(a\in C^{2,1}(M\times(-\infty,T_0))\).
Suppose that \(0<v_*\leq v^*<\infty\), with the bounds defined by
\eqref{eq:global-v-bounds} for \(J=(-\infty,T_0)\), and that
\((n,m,q)\) satisfies \eqref{cond:sign-independent}.
If \(a\) satisfies \eqref{eq:combined-coefficient-condition}
on \(M\times(-\infty,T_0)\) with a constant \(K_2\geq0\),
then there exists \(\lambda\in(0,1)\), depending only on \(n,m,q\), such that
\begin{equation}\label{eq:changing-sign-global}
\frac1{m-1}\left(\lambda\frac{|\nabla v|^2}{v}-\frac{v_t}{v}\right)
+\frac{\lambda}{m+q-1}a(x,t)u^{q-1}\leq C(K+K_2)
\end{equation}
on \(M\times(-\infty,T_0)\), where \(C>0\) depends only on
\(n,m,q,v_*,v^*\).
If \eqref{eq:combined-coefficient-condition} is replaced by
\eqref{eq:favorable-R}, with \(\delta=\frac{\lambda}{m+q-1}\), then
\begin{equation}\label{eq:favorable-global}
\frac1{m-1}\left(\lambda\frac{|\nabla v|^2}{v}-\frac{v_t}{v}\right)
+\frac{\lambda}{m+q-1}a(x,t)u^{q-1}\leq CK.
\end{equation}
\end{corollary}

\begin{remark}\label{rem:song-wu-limit}
For a fixed positive smooth function \(u\) and
\(\delta=\frac{\lambda}{m+q-1}\), the identities
\[
\begin{aligned}
G_{\lambda,\frac{\lambda}{m+q-1}}
 &=m\lambda u^{m-1}|\nabla\log u|^2-\partial_t\log u
   +\frac{\lambda}{m+q-1}au^{q-1},
\end{aligned}
\]
and
\[
\begin{aligned}
R_{\lambda,\delta}[a]
 &=mu^{m-1}\Delta a+
   \left(\frac{m+q-1}{\lambda}-1\right)a_t
\end{aligned}
\]
show that, as \(m\to1^+\), these expressions formally reduce to
the corresponding quantity and operator of Song and Wu
\cite[Theorems~1.3--1.4]{SongWu2026}, with their exponent \(p=q\).
The ranges in \eqref{cond:sign-independent} reduce to
\[
 1<q<\frac{n}{n-2}\quad(n\geq4),\qquad
 1<q<\frac8n\quad(n\leq3).
\]
In the limiting semilinear problem, the choice \(\lambda=\frac{q}{2}\)
for \(n\geq4\) gives \(\delta=\frac{1}{2}\) and
\(R_{\lambda,\delta}[a]=\Delta a+a_t\).
The sign-dependent derivative bounds in
\eqref{eq:combined-coefficient-condition} are distinct from conditions
expressed through the sign or relative size of \(R_{\lambda,\delta}[a]\).
\end{remark}

\begin{remark}\label{rem:coefficient-examples}
Condition \eqref{eq:combined-coefficient-condition} allows \(a\) to
change sign in space and time. At a point where \(a=0\), it requires
\(\Delta a\geq0\) and \(a_t\geq0\), but these derivatives need not vanish.
For \(0<2R<\operatorname{inj}_g(o)\), a real eigenfunction \(\phi\)
of \(-\Delta\) for the first positive Neumann eigenvalue \(\mu\) on
\(B(o,2R)\) has mean zero and hence changes sign \cite[\S8.3]{Canzani2013}.
For \(c\in\mathbb R\), the coefficient \(a(x,t)=e^{ct}\phi(x)\) therefore
changes sign in space and satisfies \eqref{eq:combined-coefficient-condition}
with \(K_2=\mu+|c|\), since \(\Delta a=-\mu a\) and \(a_t=ca\).

On the other hand, for \(\delta=\frac{\lambda}{m+q-1}\), if
\begin{equation}\label{eq:favorable-R}
 R_{\lambda,\delta}[a]\geq0,
\end{equation}
the contribution of \(R_{\lambda,\delta}[a]\) to
the differential inequality is nonpositive. As shown in
Remark~\ref{rem:favorable-coefficient-shift}, no derivative bounds
are needed under \eqref{eq:favorable-R}.
This applies in particular to the following coefficients.
\begin{itemize}
\item If \(a=a(x)\) and \(\Delta a\geq0\), then
\(R_{\lambda,\delta}[a]=(m-1)v\Delta a\geq0\).
\item If \(a=a(t)\) and \(a_t\geq0\), then
\(R_{\lambda,\delta}[a]\geq0\) under \eqref{cond:sign-independent},
since \(\frac{m+q-1}{\lambda}-1>0\).
\end{itemize}
\end{remark}

The global estimates yield the following Liouville theorem for
positive smooth solutions to \eqref{eq:main-source}
under uniform bounds on \(v\).
We first consider the case of constant \(a(x,t)\).

\begin{corollary}\label{cor:intro-liouville}
Let \((M^n,g)\) be a complete connected Riemannian manifold with
\(n\geq1\) and \(\Ric\geq0\), and let \(m>1\).
For a nonzero constant \(a_0\), assume that one of
\eqref{cond:nonnegative-low-q}, \eqref{cond:nonnegative-high-q}, and
\eqref{cond:nonpositive-source} holds
with \(Z=a_0u^{q-1}\).
Then, for every \(t_0\in\mathbb R\), the equation
\[
 u_t-\Delta u^m=a_0u^q
\]
admits no positive smooth ancient solution on \(M\times(-\infty,t_0]\)
satisfying \(0<v_*\leq v\leq v^*<\infty\) with constants
independent of space and time.
Consequently, there is no positive smooth eternal solution with
the same uniform bounds, and the elliptic equation
\(\Delta u^m+a_0u^q=0\) admits no positive smooth solution
satisfying these bounds on \(v\).
\end{corollary}

\begin{remark}\label{rem:li-yau-source-comparison}
Under the hypotheses of Corollary~\ref{cor:intro-liouville}, assume in addition
that \(n\geq2\) and \(q>1\). We compare \eqref{eq:constant-source-global}
with the estimates in \cite{TaheriVahidifar2025LY,MR5032506} by taking
\(\mathcal N(x,t,u)=a_0u^q\), where \(a_0\ne0\) is constant.
Set \(b=\frac{n(m-1)}{1+n(m-1)}\).
In \cite[Corollary~2.2 and equations~(2.22)--(2.25)]{TaheriVahidifar2025LY},
take constant \(\alpha>1\) and \(\beta=0\). Letting the length of the
time interval tend to infinity and then letting \(\varepsilon\downarrow0\)
gives at \((x,t_0)\)
\begin{equation}\label{eq:tv-positive-constant-comparison}
\frac{|\nabla v|^2}{\alpha(m-1)v}-\partial_t\log u+a_0u^{q-1}
\leq \frac{b\alpha}{m-1}\left(\sup_{M\times(-\infty,t_0]}u^{q-1}\right)
\begin{cases}
 (m+q-2)a_0, & a_0>0,\\[2pt]
 \dfrac{(q-1)[\alpha(m+q-1)-1]}{2(\alpha-1)}|a_0|, & a_0<0.
\end{cases}
\end{equation}
For \(a_0>0\), only \(\mu_1\) from \cite[equation~(2.22)]{TaheriVahidifar2025LY}
contributes to the right-hand side of \eqref{eq:tv-positive-constant-comparison}.
For \(a_0<0\), only \(\mu_4\) from \cite[equation~(2.23)]{TaheriVahidifar2025LY} contributes.

For the same equation, fix \(s>0\), write \(r=t-t_0+s\), and set
\(D_s=M\times(0,s]\), \(Z(x,r)=a_0u(x,t_0-s+r)^{q-1}\), and
\(\widetilde b=\frac{n(m-1)}{2+n(m-1)}\).
With the functions \(\alpha,\beta,\gamma\) and parameter \(\varepsilon\) of
\cite[Theorem~2.2]{MR5032506}, equation~(2.9) of \cite{MR5032506}
gives at \((x,t_0)\), for either sign of \(a_0\),
\begin{equation}\label{eq:tv-nodea-constant-comparison}
\begin{aligned}
&\frac{|\nabla v|^2}{\alpha(s)(m-1)v}-\partial_t\log u+a_0u^{q-1}
\leq \frac{\beta(s)}{\alpha(s)(m-1)}
+\frac{\widetilde b\alpha(s)}{m-1}
 \sup_{D_s}\big[(m+q-2)Z+\mathsf L\big]_+\\
&\quad+\frac{\sqrt{\widetilde b}}{m-1}\sup_{D_s}
 \Biggl\{\frac{\widetilde b\alpha^2}{4(\alpha-1)^2-2\varepsilon\widetilde b\alpha^2}
 \left[-(q-1)[\alpha(m+q-1)-1]Z+
 \frac{(\alpha-1)^2\beta}{\widetilde b\alpha^2}\right]_+^2\\
&\hspace{7em}+\beta(m+q-2)Z+\mathsf M\Biggr\}_+^{\frac12}.
\end{aligned}
\end{equation}
Here \([z]_+=\max\{z,0\}\), and \cite[equations~(2.2)--(2.3)]{MR5032506} give
\(\mathsf L=\frac{\gamma'}{\gamma}-\frac{2\beta}{\widetilde b}
+\frac{2(\alpha-1)\beta}{\widetilde b\alpha^2}\) and
\(\mathsf M=-\beta'-\frac{\beta^2}{\widetilde b}
-\frac{(\alpha-1)^2\beta^2}{\widetilde b\alpha^2}\).
By the hypotheses of \cite[Theorem~2.2]{MR5032506},
\(\alpha,\beta,\gamma\in C^1([0,s])\) and \(\gamma(0)=0<\gamma(r)\) for
\(0<r\leq s\). Integration of \((\log\gamma)'\)
gives \(\sup_{0<r\leq s}\frac{\gamma'(r)}{\gamma(r)}=\infty\).
Since \(u\) is bounded above, \(q>1\), and \(\alpha>1\), \(Z\) is bounded
and the first supremum in
\eqref{eq:tv-nodea-constant-comparison} is infinite for every \(s>0\).

Under \eqref{cond:nonnegative-low-q} or \eqref{cond:nonnegative-high-q}
for \(a_0>0\), and under \eqref{cond:nonpositive-source} for \(a_0<0\),
our estimate \eqref{eq:constant-source-global} always gives \(G_{\lambda,\delta}\leq0\)
with \(\delta a_0>0\). Hence \(\partial_t\log u\geq\delta a_0u^{q-1}\),
which yields Corollary~\ref{cor:intro-liouville} by integration in time.
Under the same hypotheses, the right-hand side of
\eqref{eq:tv-positive-constant-comparison} is strictly positive and that of
\eqref{eq:tv-nodea-constant-comparison} is infinite, so applying the same
time integration argument to these estimates does not give the Liouville
conclusion of Corollary~\ref{cor:intro-liouville} throughout its parameter ranges.
The choice of \(\lambda\) and \(\delta\) in \eqref{eq:constant-source-global}
allows us to retain the positive term \(\delta a_0u^{q-1}\) in the
lower bound for \(\partial_t\log u\) for either sign of \(a_0\).
The right-hand side of \eqref{eq:constant-source-global} consists only
of \(CK\), which vanishes for \(K=0\), whereas
\eqref{eq:tv-positive-constant-comparison} and
\eqref{eq:tv-nodea-constant-comparison} retain the suprema involving the source.
\end{remark}

For source terms that may change sign, condition \eqref{eq:favorable-R} gives
the following two consequences for positive smooth solutions.

\begin{corollary}\label{cor:variable-liouville}
Let \((M^n,g)\) be a complete connected Riemannian manifold with
\(n\geq1\) and \(\Ric\geq0\). Assume \eqref{cond:sign-independent}
and choose \(\lambda\) as in
Theorem~\ref{thm:intro-changing-sign-local}, with
\(\delta=\frac{\lambda}{m+q-1}\). The following assertions hold.
\begin{itemize}
\item[\textnormal{(i)}] Let \(T_0\in\mathbb R\cup\{+\infty\}\) and
\(a\in C^{2,1}(M\times(-\infty,T_0))\).
There is no positive smooth solution to \eqref{eq:main-source}
on \(M\times(-\infty,T_0)\) satisfying the uniform bounds
\(0<v_*\leq v\leq v^*<\infty\) and
\eqref{eq:favorable-R} on \(M\times(-\infty,T_0)\)
if, for some \(x_0\in M\) and \(T_1<T_0\),
\begin{equation}\label{eq:liouville-integral-condition}
 \lim_{s\to T_0^-}\int_{T_1}^{s}a(x_0,t)\,dt=+\infty.
\end{equation}
\item[\textnormal{(ii)}] If \(a=a(x)\in C^2(M)\) satisfies
\begin{equation}\label{eq:liouville-spatial-laplacian}
\Delta a\geq0\quad\text{on }M,
\end{equation}
and
\begin{equation}\label{eq:liouville-spatial-positive}
\sup_M a>0,
\end{equation}
then \eqref{eq:main-source} admits no positive smooth ancient or
eternal solution satisfying \(0<v_*\leq v\leq v^*<\infty\).
In particular, the elliptic equation \(\Delta u^m+a(x)u^q=0\)
admits no positive smooth solution with these bounds.
\end{itemize}
\end{corollary}

The proofs of Theorems~\ref{thm:intro-fixed-sign-local}
and~\ref{thm:intro-changing-sign-local} combine the Bochner inequality
in Lemma~\ref{lem:source-bochner}, the parameter estimates in
Lemmas~\ref{lem:positive-sublinear}--\ref{lem:changing-H},
and Moser iteration using the Sobolev inequality of
L.~Saloff-Coste \cite{SaloffCoste1992}.
The iteration follows the approach of Huang and Shen \cite{MR4887175},
with the treatment of the source term adapted from
Song and Wu \cite{SongWu2026}.

Conditions \eqref{eq:favorable-R} and \eqref{eq:liouville-integral-condition} in
Corollary~\ref{cor:variable-liouville} are PME analogues of those in
\cite[Corollary~1.10]{SongWu2026}. Conditions
\eqref{eq:liouville-spatial-laplacian} and \eqref{eq:liouville-spatial-positive}
for \(a=a(x)\) are PME analogues of those in
\cite[Corollary~1.11]{SongWu2026}. The uniform bounds on \(v\)
remain part of both assertions here.

The rest of the paper is organized as follows.
Section~\ref{sec:evolution} derives the pointwise differential
inequality, including the quadratic estimates for fixed-sign and
sign-changing source terms. Section~\ref{sec:moser-local} establishes
the integral estimates and proves the local gradient estimates by Moser
iteration. Section~\ref{sec:applications} derives the global gradient
estimates and their Liouville consequences.

\section{Derivation of a Bochner inequality}
\label{sec:evolution}
Throughout the rest of the manuscript, let \((M^n,g)\) be a complete Riemannian manifold
with \(n\geq1\) and \(\Ric\geq-Kg\), where \(K\geq0\).
We denote by \(dV_g\) the Riemannian volume element induced by \(g\).
Norms and inner products are taken with respect to \(g\).

We first derive the evolution inequality for the function \(G_{\lambda,\delta}\).
We then choose the parameters separately for source terms of fixed sign
and source terms that may change sign. Using these estimates, we derive
in Proposition~\ref{prop:changing-shift} a differential inequality
for the Moser iteration.

\subsection{Definition and evolution inequality}
\label{subsec:weak-formulation}
Let \(\Omega\subset M\) be open and \(J\subset\mathbb R\) an open interval.
A positive continuous function \(u\) is a weak solution to
\eqref{eq:main-source} on \(\Omega\times J\) if
\(u^m\in L^2_{\mathrm{loc}}(J,H^1_{\mathrm{loc}}(\Omega))\) and
\[
 \int_J\int_\Omega
 \bigl[-u\partial_t\varphi+\langle\nabla u^m,\nabla\varphi\rangle
       -au^q\varphi\bigr]\,dV_g\,dt=0
 \qquad(\varphi\in C_c^\infty(\Omega\times J)).
\]

We introduce the function
\begin{equation}\label{eq:G}
 G_{\lambda,\delta}
 =\frac1{m-1}\left(\lambda\frac{|\nabla v|^2}{v}
                   -\frac{v_t}{v}\right)
       +\delta a(x,t)u^{q-1},
\end{equation}
where \(0<\lambda<1\) and
\(\delta\in\mathbb R\) are constants to be chosen.

Substituting \eqref{eq:v} into \eqref{eq:main-source}, we obtain
\begin{equation}\label{eq:v-source}
 v_t=(m-1)v\Delta v+|\nabla v|^2+(m-1)va(x,t)u^{q-1}.
\end{equation}
Put \(\Lop=\partial_t-(m-1)v\Delta\).
We first derive the evolution identity for the source term.

\begin{lemma}\label{lem:power-composite}
Let \(u\) be a positive smooth solution to \eqref{eq:main-source}.
Then
\begin{align}
 \Lop(au^{q-1})
 ={}&u^{q-1}\bigl[a_t-(m-1)v\Delta a
 -2(q-1)\langle\nabla a,\nabla v\rangle\bigr]\notag\\
 &+\frac{(q-1)(m+1-q)}{m-1}
 au^{q-1}\frac{|\nabla v|^2}{v}
 +(q-1)a^2u^{2q-2}.
 \label{eq:L-power-composite}
\end{align}
\end{lemma}

Combining this identity with the Bochner formula gives the
following inequality for \(G_{\lambda,\delta}\).

\begin{lemma}\label{lem:source-bochner}
Let \(0<\lambda<1\), \(\delta\in\mathbb R\setminus\{0\}\), and let \(u\) satisfy
\eqref{eq:main-source}.
Then
\begin{align}
 \Lop G_{\lambda,\delta}
 \leq{}&2m\langle\nabla G_{\lambda,\delta},\nabla v\rangle
 +2\lambda K|\nabla v|^2-\delta u^{q-1}R_{\lambda,\delta}[a]\notag\\
 &+H_{\lambda,\delta}\left(G_{\lambda,\delta},\frac{|\nabla v|^2}{(m-1)v},au^{q-1}\right),
 \label{eq:bochner}
\end{align}
where
\begin{equation}\label{eq:R}
\begin{aligned}
 R_{\lambda,\delta}[a]
 ={}&(m-1)v\Delta a+\frac{1-\delta}{\delta}a_t
 -\frac{2[\lambda-\delta(m+q-1)]}{\delta}
 \langle\nabla v,\nabla a\rangle,
\end{aligned}
\end{equation}
and
\begin{equation}\label{eq:H}
 H_{\lambda,\delta}(X,Y,Z)
 =-AX^2-dXY-EY^2+B_0 XZ+BYZ-C_\delta Z^2.
\end{equation}
The coefficients \(A,d,E,B_0,B\), and \(C_\delta\) are defined by
\begin{equation}\label{eq:coefficients}
\begin{aligned}
A&=m-1+\frac{2\lambda}{n},
 \qquad d=\frac{4\lambda(1-\lambda)}n,\\
 E&=\lambda(1-\lambda)
 \left(m-1+\frac{2(1-\lambda)}n\right),
 \qquad B_0=q-m-\frac{4\lambda}n+2A\delta,\\
 B&=\lambda(q-1)-\frac{4\lambda(1-\lambda)}n
 +\delta\left[\frac{4\lambda(1-\lambda)}n
 -(q-1)(m+q-1)\right],
\end{aligned}
\end{equation}
and
\begin{equation}\label{eq:coefficient-C}
\begin{aligned}
C_\delta&=\frac{2\lambda}n
 -\left(m-1+\frac{4\lambda}n\right)\delta+A\delta^2.
\end{aligned}
\end{equation}
\end{lemma}

\begin{proof}
We compute the evolution of the two quotients in \(G_{\lambda,\delta}\)
and then incorporate the source term.
The Bochner formula reads
\[
 \Delta|\nabla v|^2
 =2|\nabla^2v|^2+2\Ric(\nabla v,\nabla v)
 +2\langle\nabla v,\nabla\Delta v\rangle.
\]
From \eqref{eq:v},
\(\nabla u=\frac{u\nabla v}{(m-1)v}\) and
\(u_t=\frac{uv_t}{(m-1)v}\), so
\[
\begin{aligned}
\nabla(vau^{q-1})
 &=\frac{m+q-2}{m-1}au^{q-1}\nabla v+vu^{q-1}\nabla a,
\end{aligned}
\]
and
\[
\begin{aligned}
\partial_t(vau^{q-1})
 &=\frac{m+q-2}{m-1}au^{q-1}v_t+vu^{q-1}a_t.
\end{aligned}
\]
Differentiating \eqref{eq:v-source} gives
\[
\partial_t|\nabla v|^2
 =2\langle\nabla v,\nabla v_t\rangle
 =2(m-1)\langle\nabla v,\nabla(v\Delta v)\rangle
 +2\langle\nabla v,\nabla|\nabla v|^2\rangle
+2(m-1)\langle\nabla v,\nabla(vau^{q-1})\rangle.
\]
Subtracting \((m-1)v\Delta|\nabla v|^2\) yields
\begin{align*}
 \Lop|\nabla v|^2
 ={}&2(m-1)\bigl[\langle\nabla v,\nabla(v\Delta v)\rangle
 -v\langle\nabla v,\nabla\Delta v\rangle\bigr]
 +2\langle\nabla v,\nabla|\nabla v|^2\rangle\\
 &+2(m-1)\langle\nabla v,\nabla(vau^{q-1})\rangle
 -2(m-1)v|\nabla^2v|^2\\
 &-2(m-1)v\Ric(\nabla v,\nabla v)
 ={}2(m-1)|\nabla v|^2\Delta v
 +2\langle\nabla v,\nabla|\nabla v|^2\rangle\\
 &+2(m+q-2)au^{q-1}|\nabla v|^2
 +2(m-1)vu^{q-1}\langle\nabla a,\nabla v\rangle\\
 &-2(m-1)v|\nabla^2v|^2
 -2(m-1)v\Ric(\nabla v,\nabla v).
\end{align*}
For every smooth function \(\phi\), the quotient rule gives
\begin{equation}\label{eq:quotient}
 \Lop\left(\frac\phi v\right)
 =\frac{\Lop\phi}{v}-\frac{\phi}{v^2}\Lop v
 +2(m-1)\left\langle\nabla\left(\frac\phi v\right),\nabla v\right\rangle.
\end{equation}
Applying \eqref{eq:quotient} with \(\phi=|\nabla v|^2\), we obtain
\[
\Lop\left(\frac{|\nabla v|^2}{v}\right)
 ={}\frac{\Lop|\nabla v|^2}{v}
 -\frac{|\nabla v|^2}{v}
 \left[\frac{|\nabla v|^2}{v}+(m-1)au^{q-1}\right]
+2(m-1)\left\langle
 \nabla\left(\frac{|\nabla v|^2}{v}\right),\nabla v\right\rangle.
\]
Using \eqref{eq:v-source} and
\[
 \frac1v\nabla|\nabla v|^2
 =\nabla\left(\frac{|\nabla v|^2}{v}\right)
 +\frac{|\nabla v|^2}{v^2}\nabla v,
\]
we obtain
\begin{align*}
 \Lop\left(\frac{|\nabla v|^2}{v}\right)
 ={}&2m\left\langle\nabla\left(\frac{|\nabla v|^2}{v}\right),
 \nabla v\right\rangle
 -2(m-1)|\nabla^2v|^2-2(m-1)\Ric(\nabla v,\nabla v)\\
 &+2\frac{v_t}{v}\frac{|\nabla v|^2}{v}
 -\left(\frac{|\nabla v|^2}{v}\right)^2
 +(2q-m-1)au^{q-1}\frac{|\nabla v|^2}{v}
 +2(m-1)u^{q-1}\langle\nabla a,\nabla v\rangle.
\end{align*}
For the second quotient, differentiating \eqref{eq:v-source} in time gives
\begin{align*}
 v_{tt}
 ={}&(m-1)v\Delta v_t+(m-1)v_t\Delta v
 +2\langle\nabla v,\nabla v_t\rangle
 +(m-1)\partial_t(vau^{q-1})\\
 ={}&(m-1)v\Delta v_t+(m-1)v_t\Delta v
 +2\langle\nabla v,\nabla v_t\rangle
 +(m+q-2)au^{q-1}v_t
 +(m-1)vu^{q-1}a_t.
\end{align*}
Hence
\[
 \Lop v_t=(m-1)v_t\Delta v+2\langle\nabla v,\nabla v_t\rangle
 +(m+q-2)au^{q-1}v_t+(m-1)vu^{q-1}a_t.
\]
Substitution in \eqref{eq:quotient} yields
\begin{align*}
 \Lop\left(\frac{v_t}{v}\right)
 ={}&(m-1)\frac{v_t}{v}\Delta v
 +\frac2v\langle\nabla v,\nabla v_t\rangle
 +(m+q-2)au^{q-1}\frac{v_t}{v}
 +(m-1)u^{q-1}a_t\\
 &-\frac{v_t}{v}
 \left[\frac{|\nabla v|^2}{v}+(m-1)au^{q-1}\right]
 +2(m-1)\left\langle\nabla\left(\frac{v_t}{v}\right),
 \nabla v\right\rangle\\
 ={}&2m\left\langle\nabla\left(\frac{v_t}{v}\right),
 \nabla v\right\rangle
 +\left(\frac{v_t}{v}\right)^2
 +(q-m)au^{q-1}\frac{v_t}{v}
 +(m-1)u^{q-1}a_t.
\end{align*}
Here we use \eqref{eq:v-source} and
\(\frac{\nabla v_t}{v}=\nabla(\frac{v_t}{v})+(\frac{v_t}{v^2})\nabla v\).
Using the two quotient identities together with
\[
2\lambda\frac{v_t}{v}\frac{|\nabla v|^2}{v}
 -\lambda\left(\frac{|\nabla v|^2}{v}\right)^2
 -\left(\frac{v_t}{v}\right)^2
 =-\lambda(1-\lambda)\left(\frac{|\nabla v|^2}{v}\right)^2
-\left(\lambda\frac{|\nabla v|^2}{v}-\frac{v_t}{v}\right)^2,
\]
we obtain
\begin{align}
 &\Lop\left[\frac{1}{m-1}
 \left(\lambda\frac{|\nabla v|^2}{v}-\frac{v_t}{v}\right)\right]
 ={}2m\left\langle
 \nabla\left[\frac{1}{m-1}
 \left(\lambda\frac{|\nabla v|^2}{v}-\frac{v_t}{v}\right)\right],
 \nabla v\right\rangle\notag\\
 &-2\lambda|\nabla^2v|^2-2\lambda\Ric(\nabla v,\nabla v)
 -\frac{\lambda(1-\lambda)}{m-1}
 \left(\frac{|\nabla v|^2}{v}\right)^2\notag\\
 &-\frac1{m-1}
 \left(\lambda\frac{|\nabla v|^2}{v}-\frac{v_t}{v}\right)^2
 +\frac{q-m}{m-1}au^{q-1}
 \left(\lambda\frac{|\nabla v|^2}{v}-\frac{v_t}{v}\right)\notag\\
 &+\frac{\lambda(q-1)}{m-1}au^{q-1}\frac{|\nabla v|^2}{v}
 +2\lambda u^{q-1}\langle\nabla a,\nabla v\rangle
 -u^{q-1}a_t.
 \label{eq:L-F}
\end{align}
Moreover,
\[
\begin{aligned}
 &\nabla\left[\frac{1}{m-1}
 \left(\lambda\frac{|\nabla v|^2}{v}-\frac{v_t}{v}\right)\right]
 =\nabla G_{\lambda,\delta}-\delta u^{q-1}\nabla a
 -\frac{\delta(q-1)}{m-1}\frac{au^{q-1}}v\nabla v.
\end{aligned}
\]
Adding \(\delta\) times \eqref{eq:L-power-composite} to
\eqref{eq:L-F} therefore gives the exact identity
\begin{equation}\label{eq:L-G-exact}
\begin{aligned}
 \Lop G_{\lambda,\delta}
 ={}&2m\langle\nabla G_{\lambda,\delta},\nabla v\rangle
 -2\lambda|\nabla^2v|^2-2\lambda\Ric(\nabla v,\nabla v)\\
 &-\frac{\lambda(1-\lambda)}{m-1}
 \left(\frac{|\nabla v|^2}{v}\right)^2
 -(m-1)\bigl(G_{\lambda,\delta}-\delta au^{q-1}\bigr)^2
 +(q-m)au^{q-1}G_{\lambda,\delta}
 +(m-1)\delta a^2u^{2q-2}\\
 &+\frac{q-1}{m-1}\bigl[\lambda-\delta(m+q-1)\bigr]
 au^{q-1}\frac{|\nabla v|^2}{v}-\delta u^{q-1}R_{\lambda,\delta}[a].
\end{aligned}
\end{equation}
Finally, \eqref{eq:v-source} and \eqref{eq:G} imply
\[
 \Delta v=-G_{\lambda,\delta}
 -\frac{1-\lambda}{m-1}\frac{|\nabla v|^2}{v}
 -(1-\delta)au^{q-1}.
\]
Consequently,
\[
\begin{aligned}
 -2\lambda|\nabla^2v|^2
 &\leq-\frac{2\lambda}n(\Delta v)^2
 =-\frac{2\lambda}n
 \left(G_{\lambda,\delta}
 +\frac{1-\lambda}{m-1}\frac{|\nabla v|^2}{v}
 +(1-\delta)au^{q-1}\right)^2.
\end{aligned}
\]
Substituting this Hessian bound into \eqref{eq:L-G-exact}
and expanding the two squares, we obtain \eqref{eq:H}--\eqref{eq:coefficient-C}.
Applying the lower Ricci bound yields \eqref{eq:bochner} and completes the proof.
\end{proof}

\subsection{Quadratic estimates for source terms of fixed sign}
We now estimate \(H_{\lambda,\delta}(X,Y,Z)\) for
\(X>0\), \(Y\geq0\), and \(Z\in\mathbb R\), with \(0<\lambda<1\).
The factorization
\begin{equation}\label{eq:C-positive}
C_\delta=(1-\delta)
 \left[\frac{2\lambda}{n}(1-\delta)-(m-1)\delta\right]
\end{equation}
shows that \(C_\delta>0\) if
\(\delta<\frac{2\lambda}{n(m-1)+2\lambda}\). This includes both
\(\delta<0\) and the positive choices used below.

Suppose first that \(Z\geq0\).
We treat \(q\leq1\) and \(q>1\) separately, with \(0<\lambda<1\)
throughout. The first case follows by controlling the signs of the mixed terms.

\begin{lemma}\label{lem:positive-sublinear}
Let \(n\geq1\), \(m>1\), and \(q\leq1\), and fix any \(\lambda\in(0,1)\).
For every sufficiently small \(\delta>0\), one has
\begin{equation}\label{eq:sublinear-coercivity}
 H_{\lambda,\delta}(X,Y,Z)
 \leq-c_1X^2-c_2XY-c_3Z^2
 \qquad (X>0,\ Y,Z\geq0),
\end{equation}
where \(c_1=A>0\), \(c_2=d>0\), and \(c_3=C_\delta>0\),
with \(A,d,C_\delta\) defined in
\eqref{eq:coefficients}--\eqref{eq:coefficient-C}.
The smallness threshold for \(\delta\) depends only on
\(n,m,q,\lambda\). For any fixed admissible choice, the \(c_i\)
depend only on \(n,m,\lambda,\delta\). Fixing, for example,
\(\lambda=\frac{1}{2}\) and then \(\delta\) in terms of \(n,m,q\)
makes these constants depend only on \(n,m,q\).
\end{lemma}
\begin{proof}
Choose \(\delta>0\) so small that
\[
\delta<\min\left\{\frac12,
 \frac{2\lambda}{n(m-1)+2\lambda}\right\},
\]
and
\[
\lambda-\delta(m+q-1)>0.
\]
Substituting the coefficients in
\eqref{eq:coefficients}--\eqref{eq:coefficient-C} into
\eqref{eq:H} gives
\[
\begin{aligned}
 H_{\lambda,\delta}
 ={}&-AX^2-dXY-EY^2-C_\delta Z^2+\left[q-m-\frac{4\lambda}{n}+2A\delta\right]XZ\\
 &+\left\{(q-1)[\lambda-\delta(m+q-1)]
 -\frac{4\lambda(1-\lambda)}{n}(1-\delta)\right\}YZ.
\end{aligned}
\]
For fixed \(0<\lambda<1\) and \(q\leq1\), take \(\delta>0\)
sufficiently small that
\[
 \lambda(q-1)-\frac{4\lambda(1-\lambda)}{n}+\delta\left[\frac{4\lambda(1-\lambda)}{n}
 -(q-1)(m+q-1)\right]<0.
\]
The \(XZ\) coefficient also satisfies
\[
 B_0=q-1+(m-1)(2\delta-1)
 -\frac{4\lambda}{n}(1-\delta)<0,
\]
and the full \(Z^2\) coefficient is
\[
 -\frac{2\lambda}{n}(1-\delta)^2
 +(m-1)\delta(1-\delta)=-C_\delta<0.
\]
Since \(XZ,YZ\geq0\) and \(E>0\), these inequalities give
\[
 H_{\lambda,\delta}\leq-AX^2-dXY-C_\delta Z^2,
\]
which proves \eqref{eq:sublinear-coercivity}.
\end{proof}

We now determine the parameters \(\lambda\) and \(\delta\) for the superlinear case, using
\(F\) and the notation introduced before the parameter conditions
\eqref{cond:nonnegative-low-q}--\eqref{cond:sign-independent}.
\begin{lemma}\label{lem:delta-admissibility-cases}
Let \(n\geq1\), \(m>1\), and \(1<q\leq m\).
Suppose that one of the parameter conditions
\eqref{cond:low-q-equal}--\eqref{cond:low-q-interior} holds.
Then there exists a \(\lambda\in(0,1)\) satisfying
\[
 0<\frac{(q-1)(2\lambda-1)+(m-1)(1-\lambda)}
 {(q-1)(m+q-1)+2(m-1)(1-\lambda)}<\frac{2\lambda}{n(m-1)+2\lambda}.
\]
\end{lemma}
\begin{proof}
Since $1<q\leq m$, we have
	\[
	(q-1)(2\lambda-1)+(m-1)(1-\lambda)=(m-q)(1-\lambda)+(q-1)\lambda>0.
	\]
	This proves 
	\[
	 0<\frac{(q-1)(2\lambda-1)+(m-1)(1-\lambda)}
	{(q-1)(m+q-1)+2(m-1)(1-\lambda)}.
	\]
It remains to verify
\[
\frac{(q-1)(2\lambda-1)+(m-1)(1-\lambda)}
{(q-1)(m+q-1)+2(m-1)(1-\lambda)}<\frac{2\lambda}{n(m-1)+2\lambda},
\]
which is equivalent to $F(\lambda)<0$.
If \(q=m\), then 
\[
	F(\lambda)
	=(m-1)\lambda\bigl[6\lambda-6+(n-4)(m-1)\bigr].
\] Hence $F(\lambda)<0$ is equivalent to $0<\lambda<1-\frac{(n-4)(m-1)}6$.
 This proves the assertion under \eqref{cond:low-q-equal}.

Suppose now that \(1<q<m\). Since
\[
F(\lambda)=n(m-1)(m-q)(1-\lambda)+(q-1)[(n-2)(m-1)-2(q-1)]\lambda
-2(m+2q-3)\lambda(1-\lambda),
\]
we have \(F(1)<0\) if \(2(q-1)>(n-2)(m-1)\), and \(F\) is
negative for \(\lambda<1\) sufficiently close to \(1\).
Since \(q<m\), this is precisely the parameter range in
\eqref{cond:low-q-endpoint}.

It remains to consider \(2(q-1)\leq(n-2)(m-1)\).
Dividing by \(\lambda(1-\lambda)>0\), we obtain
\[
\begin{aligned}
\frac{F(\lambda)}{\lambda(1-\lambda)}
={}&\frac{n(m-1)(m-q)}{\lambda}+\frac{(q-1)[(n-2)(m-1)-2(q-1)]}{1-\lambda}
-2(m+2q-3).
\end{aligned}
\]
Put
\[
a=n(m-1)(m-q),
\]
and
\[
b=(q-1)[(n-2)(m-1)-2(q-1)].
\]
Then \(a>0\) and \(b\ge0\), and
\[
\inf_{0<\lambda<1}
\frac{F(\lambda)}{\lambda(1-\lambda)}=(\sqrt a+\sqrt b)^2-2(m+2q-3).
\]
If \(b>0\), the infimum is attained at
\(\lambda=\frac{\sqrt a}{\sqrt a+\sqrt b}\in(0,1)\). If \(b=0\), one can choose $\lambda$ sufficiently close to 1 to ensure $F(\lambda)<0$.
Hence \eqref{cond:low-q-interior} yields a value
\(\lambda\in(0,1)\) for which \(F(\lambda)<0\).
\end{proof}
We next consider \(q>m\), with \(D,J,U,\lambda_0,P\) and
\(\kappa_0,\kappa_1,\kappa\) as introduced before
\eqref{cond:nonnegative-low-q}.
\begin{lemma}\label{lem:delta-admissibility-high-q}
Let \(n\geq1\) and \(1<m<q\). Suppose that one of the parameter
conditions \eqref{cond:high-q-left}--\eqref{cond:high-q-interior} holds.
Then there exists $\lambda\in(\lambda_0,1)$ such that $P(\lambda)>0$.
\end{lemma}
\begin{proof}
Throughout this proof, we assume \(1<m<q\).
Then \(0<\lambda_0<1\) and
\(D(\lambda)>0\) for \(\lambda\in(\lambda_0,1)\).
Write
\[
J(\lambda)=q(q-m)(m+q-2)+(m-1)\lambda[(q+1)(m+q-2)-(m+2q-3)\lambda].
\]
For \(\lambda\in(\lambda_0,1)\), the inequality
\[
 (q+1)(m+q-2)-(m+2q-3)\lambda
 >q(m-1)+(q-1)^2>0
\]
implies that \(J(\lambda)>0\) on \((\lambda_0,1)\).
Substituting $\lambda=\lambda_0$ and $\lambda=1$ into $P(\lambda)$, we obtain
\[
\begin{aligned}
 P(\lambda_0)=&\frac{(q-m)^2(q-1)^2
 [(m+q-1)(2q-m-1)+2(m-1)]^2}{(2q-m-1)^4}\\
 &\quad\times[16(q-1)-n(2q-m-1)^2],
\end{aligned}
\]
and
\[
 P(1)=(q-1)^2(m+q-2)(m+q-1)\{8(q-1)-n[(q-m)^2+m+q-2]\}.
\]
Under \eqref{cond:high-q-left}, we have
\(16(q-1)>n(2q-m-1)^2\),
and hence \(P(\lambda_0)>0\).
By the continuity of \(P\) with respect to \(\lambda\), we have
\(P(\lambda)>0\) for \(\lambda>\lambda_0\) sufficiently close to
\(\lambda_0\), with \(\lambda<1\).

Similarly, \eqref{cond:high-q-right} is equivalent to
\(8(q-1)>n[(q-m)^2+m+q-2]\), and hence gives \(P(1)>0\).
Again by the continuity of \(P\) with respect to \(\lambda\),
\(P(\lambda)>0\) for \(\lambda<1\) sufficiently close to \(1\),
with \(\lambda>\lambda_0\).

It remains to consider \eqref{cond:high-q-interior}. Let
\[
 l(\lambda)=
 \frac{(1-\lambda)P(\lambda_0)+(\lambda-\lambda_0)P(1)}{1-\lambda_0}.
\]
Since \(P(\lambda)-l(\lambda)\) vanishes at
\(\lambda=\lambda_0\) and \(\lambda=1\), there is a quadratic
polynomial \(h\) such that
\[
 P(\lambda)=l(\lambda)
 +(\lambda-\lambda_0)(1-\lambda)h(\lambda),
\]
where
\[
 h(\lambda)=-p_4\bigl[\lambda^2+(1+\lambda_0)\lambda
                   +1+\lambda_0+\lambda_0^2\bigr]-p_3(\lambda+1+\lambda_0)-p_2.
\]
\begin{samepage}
Direct computations yield
\[
(1-\lambda_0)^2h(\lambda_0)=\kappa_0,
\]
and
\[
(1-\lambda_0)^2h(1)=\kappa_1.
\]
\end{samepage}
Since \(p_4>0\), we have \(h''(\lambda)=-2p_4<0\), so \(h\) is
strictly concave. Thus, for \(\lambda\in(\lambda_0,1)\),
\[
\begin{aligned}
 h(\lambda)
 &>\frac{1-\lambda}{1-\lambda_0}h(\lambda_0)
   +\frac{\lambda-\lambda_0}{1-\lambda_0}h(1)
 \geq\min\{h(\lambda_0),h(1)\}
 =\frac{\kappa}{(1-\lambda_0)^2}.
\end{aligned}
\]
Consequently, \(P(\lambda)>Q(\lambda)\), where we denote
\[
 Q(\lambda)=l(\lambda)
 +\frac{\kappa(\lambda-\lambda_0)(1-\lambda)}{(1-\lambda_0)^2}.
\]
Condition \eqref{cond:high-q-interior} implies
\(\kappa>|P(1)-P(\lambda_0)|\).
Thus the maximum of \(Q\) is attained at
\[
 \widehat\lambda=\lambda_0+
 (1-\lambda_0)\frac{\kappa+P(1)-P(\lambda_0)}{2\kappa}
 \in(\lambda_0,1).
\]
At \(\lambda=\widehat\lambda\),
\[
 Q(\widehat\lambda)=
 \frac{[\kappa+P(\lambda_0)+P(1)]^2-4P(\lambda_0)P(1)}{4\kappa}>0,
\]
where the last inequality follows from
\(\kappa+P(\lambda_0)+P(1)>2\sqrt{P(\lambda_0)P(1)}\).
Therefore \(P(\widehat\lambda)>0\), completing the proof.
\end{proof}

\begin{remark}\label{rem:high-q-F-negative}
For \(q>m>1\) and \(\lambda\in(\lambda_0,1)\), the positivity of
\(J(\lambda)\) proved above gives \(U(\lambda)<0\).
Hence \(F(\lambda)<U(\lambda)\) implies \(F(\lambda)<0\).
However, the three parameter conditions in
\eqref{cond:nonnegative-high-q} are sufficient, not necessary,
for the existence of such a \(\lambda\).
\end{remark}

Under the respective conditions of Lemmas~\ref{lem:delta-admissibility-cases}
and~\ref{lem:delta-admissibility-high-q}, we obtain the following bound for
\(H_{\lambda,\delta}\).
\begin{lemma}\label{lem:positive-superlinear-W}
Suppose that \(X>0\), \(Y\geq0\), \(q>1\), and either
\eqref{cond:nonnegative-low-q} or \eqref{cond:nonnegative-high-q} holds.
Then there exist \(0<\lambda<1\), \(0<\delta<1\), and constants
\(c_i=c_i(n,m,q)>0\), \(i=1,2,3\), all depending only on
\(n,m,q\), such that
\[
 H_{\lambda,\delta}(X,Y,Z)
 \leq-c_1X^2-c_2XY-c_3Z^2.
\]
\end{lemma}
\begin{proof}
For \(0<\lambda<1\), \(X>0\), and
\(Y,Z\geq0\), put
\[
 W=X+(1-\lambda)Y>0.
\]
Substituting \(X=W-(1-\lambda)Y\) into \eqref{eq:H} gives
\[
\begin{aligned}
 H_{\lambda,\delta}
 ={}&-AW^2+[2A(1-\lambda)-d]WY-[A(1-\lambda)^2-d(1-\lambda)+E]Y^2\\
 &+B_0 WZ+[B-(1-\lambda)B_0]YZ-C_\delta Z^2.
\end{aligned}
\]
We have
\[
\begin{aligned}
 &-AW^2+[2A(1-\lambda)-d]WY-[A(1-\lambda)^2-d(1-\lambda)+E]Y^2
 =-\frac{2\lambda}{n}W^2\\
 &-(m-1)\lambda W^2
 -(m-1)(1-\lambda)(W-Y)^2.
\end{aligned}
\]
To isolate the mixed terms, we complete the square in \(W,Z\)
and collect the \(YZ\) terms. This gives
\[
\begin{aligned}
 &H_{\lambda,\delta}(W-(1-\lambda)Y,Y,Z)
 =-\frac{2\lambda}{n}[W+(1-\delta)Z]^2+[q-m+2(m-1)\delta]WZ\\
 &+\Bigl\{(q-1)[2\lambda-1-\delta(m+q-1)]+(m-1)(1-\lambda)(1-2\delta)\Bigr\}YZ\\
 &-(m-1)\lambda W^2
 -(m-1)(1-\lambda)(W-Y)^2+(m-1)\delta(1-\delta)Z^2.
\end{aligned}
\]
By Lemmas~\ref{lem:delta-admissibility-cases}
and~\ref{lem:delta-admissibility-high-q} and
Remark~\ref{rem:high-q-F-negative}, under either
\eqref{cond:nonnegative-low-q} or \eqref{cond:nonnegative-high-q}
we can choose \(\lambda\in(0,1)\) as in the corresponding lemma
so that \(F(\lambda)<0\).
For these choices of \(\lambda\), the inequality \(F(\lambda)<0\)
is equivalent to choosing \(\delta\) such that
\begin{equation}\label{eq:superlinear-delta-definition}
\delta=
 \frac{(q-1)(2\lambda-1)+(m-1)(1-\lambda)}
 {(q-1)(m+q-1)+2(m-1)(1-\lambda)},
\end{equation}
and
\begin{equation}\label{eq:superlinear-delta-choice}
0<\delta<\frac{2\lambda}{n(m-1)+2\lambda}.
\end{equation}
With \eqref{eq:superlinear-delta-definition}, we have
\[
 (q-1)[2\lambda-1-\delta(m+q-1)]
 +(m-1)(1-\lambda)(1-2\delta)=0.
\]
Thus the coefficient of \(YZ\) vanishes.

\medskip\noindent
\textbf{Case \eqref{cond:nonnegative-low-q}.} We obtain
\[
\begin{aligned}
 H_{\lambda,\delta}
 ={}&-\left[\frac{2\lambda}{n}
       -\frac{(m-1)\delta}{1-\delta}\right]
       [W+(1-\delta)Z]^2+(q-m)WZ\\
 &-(m-1)\left(\lambda+\frac{\delta}{1-\delta}\right)W^2
 -(m-1)(1-\lambda)(W-Y)^2.
\end{aligned}
\]
By \eqref{eq:superlinear-delta-choice},
\(\frac{2\lambda}{n}-\frac{(m-1)\delta}{1-\delta}>0\).
Since \((q-m)WZ\leq0\), Lemma~\ref{lem:delta-admissibility-cases}
provides a choice of \(\lambda\) for which this identity implies
\(H_{\lambda,\delta}\leq-c_1X^2-c_2XY-c_3Z^2\),
with \(c_i=c_i(n,m,q)>0\).

\medskip\noindent
\textbf{Case \eqref{cond:nonnegative-high-q}.}
We retain part of the negative square by choosing
a parameter \(s\) satisfying
\begin{equation}\label{eq:superlinear-s-choice}
 0<s<\frac{2\lambda}{n}-\frac{(m-1)\delta}{1-\delta},
\end{equation}
where the upper bound for \(\delta\) in \eqref{eq:superlinear-delta-choice}
ensures that the interval in \eqref{eq:superlinear-s-choice} is nonempty
and that
\[
 \left(\frac{2\lambda}{n}-s\right)(1-\delta)^2
 -(m-1)\delta(1-\delta)>0.
\]
Dropping \(-(m-1)(1-\lambda)(W-Y)^2\), we obtain
\begin{align*}
 H_{\lambda,\delta}
 \leq{}&-s[W+(1-\delta)Z]^2
 -\left(\frac{2\lambda}{n}-s\right)[W+(1-\delta)Z]^2\\
 &+[q-m+2(m-1)\delta]WZ
 -(m-1)\lambda W^2+(m-1)\delta(1-\delta)Z^2\\
 =&-s[W+(1-\delta)Z]^2-W^2\Biggl\{
 \left[\left(\frac{2\lambda}{n}-s\right)(1-\delta)^2
 -(m-1)\delta(1-\delta)\right]\left(\frac ZW\right)^2\\
 &-\left[q-m+2(m-1)\delta
 -2\left(\frac{2\lambda}{n}-s\right)(1-\delta)\right]\frac ZW+\frac{2\lambda}{n}-s+(m-1)\lambda\Biggr\}.
\end{align*}
For \(a>0\) and \(b,x\in\mathbb R\), we have the elementary inequality
\[
 -ax^2+bx\leq\frac{b^2}{4a}.
\]
Applying it with \(x=\frac{Z}{W}\),
\[
 a=\left(\frac{2\lambda}{n}-s\right)(1-\delta)^2
 -(m-1)\delta(1-\delta)>0,
\]
and
\[
 b=q-m+2(m-1)\delta
 -2\left(\frac{2\lambda}{n}-s\right)(1-\delta),
\]
we obtain
\begin{equation}\label{eq:superlinear-square-bound}
\begin{aligned}
 H_{\lambda,\delta}&(W-(1-\lambda)Y,Y,Z)
 \leq{}-s[W+(1-\delta)Z]^2\\
 &+W^2\Biggl\{
 \frac{\left[q-m+2(m-1)\delta
 -2\left(\frac{2\lambda}{n}-s\right)(1-\delta)\right]^2}
 {4\left[\left(\frac{2\lambda}{n}-s\right)(1-\delta)^2
 -(m-1)\delta(1-\delta)\right]}-\left(\frac{2\lambda}{n}-s\right)
 -(m-1)\lambda\Biggr\}.
\end{aligned}
\end{equation}
For \(\lambda\) chosen in Lemma~\ref{lem:delta-admissibility-high-q}
and \(\delta\) given by \eqref{eq:superlinear-delta-definition},
direct computations using \eqref{eq:coefficients}--\eqref{eq:coefficient-C}
show that the coefficient of \(W^2\) in
\eqref{eq:superlinear-square-bound} at \(s=0\) is
\[
\begin{aligned}
&\frac{\left[q-m+2(m-1)\delta-\frac{4\lambda}{n}(1-\delta)\right]^2}
 {4\left[\frac{2\lambda}{n}(1-\delta)^2-(m-1)\delta(1-\delta)\right]}
 -\frac{2\lambda}{n}-(m-1)\lambda\\
&\quad=\frac{J(\lambda)}
 {nD(\lambda)^2\left[\frac{2\lambda}{n}(1-\delta)^2-(m-1)\delta(1-\delta)\right]}
 [F(\lambda)-U(\lambda)]<0.
\end{aligned}
\]
Here Lemma~\ref{lem:delta-admissibility-high-q} gives
\(J(\lambda)>0\) and \(F(\lambda)<U(\lambda)\) for the chosen
\(\lambda\), while \eqref{eq:superlinear-delta-choice} gives
\(\frac{2\lambda}{n}(1-\delta)^2-(m-1)\delta(1-\delta)>0\).
Therefore, by continuity, we can choose \(s>0\) sufficiently small,
depending only on \(n,m,q\), so that \eqref{eq:superlinear-s-choice}
holds and the coefficient of \(W^2\) remains negative.
Consequently, \eqref{eq:superlinear-square-bound} yields
\[
\begin{aligned}
 H_{\lambda,\delta}(X,Y,Z)
 &\leq-s[W+(1-\delta)Z]^2
 =-s[X+(1-\lambda)Y+(1-\delta)Z]^2\\
 &\leq-sX^2-2s(1-\lambda)XY-s(1-\delta)^2Z^2.
\end{aligned}
\]
This completes the proof of Lemma~\ref{lem:positive-superlinear-W}.
\end{proof}

We next consider \(Z\leq0\).
In this case, we choose \(\delta<0\) to obtain the same type of estimate.

\begin{lemma}\label{lem:negative-source-bound}
Suppose that \(X>0\), \(Y\geq0\), \(n\geq1\), \(m>1\), and
\eqref{cond:nonpositive-source} holds.
There exist \(0<\lambda<1\), \(\delta<0\), and constants
\(c_1,c_2,c_3>0\), depending only on \(n,m,q\), such that
\[
 H_{\lambda,\delta}(X,Y,Z)
 \leq-c_1X^2-c_2XY-c_3Z^2.
\]
\end{lemma}
\begin{proof}
Choose \(\delta\) and \(\lambda\) satisfying
\[
\delta=-1-\frac{(q-m)^2}{4(m-1)(q-1)}<0,
\]
and
\[
0<\lambda<\min\left\{1,
 \frac{-n\delta(q-1)(m+q-1)}{8(1-\delta)}\right\}.
\]
Then
\[
B=\lambda(q-1)-\frac{4\lambda(1-\lambda)}n(1-\delta)
       -\delta(q-1)(m+q-1)
>\lambda(q-1)-\frac\delta2(q-1)(m+q-1)>0.
\]
Recalling \(A,B_0,C_\delta\) from
\eqref{eq:coefficients}--\eqref{eq:coefficient-C},
we have \(C_\delta>0\) by \eqref{eq:C-positive}, and
\[
4AC_\delta-B_0^2
 =\frac{8\lambda(q-1)}n-(q-m)^2-4A(q-1)\delta
 =4A(q-1)+\frac{8\lambda(q-1)}n
+\frac{2\lambda(q-m)^2}{n(m-1)}>0.
\]
We may therefore choose \(\frac{B_0^2}{4C_\delta}<\rho<A\).
By Young's inequality, we have
\[
 B_0XZ\leq\rho X^2+\frac{B_0^2}{4\rho}Z^2.
\]
Since \(BYZ\leq0\) and \(E>0\), it follows that
\[
H_{\lambda,\delta}
 \leq-AX^2-dXY-EY^2+B_0 XZ-C_\delta Z^2
 \leq-(A-\rho)X^2-dXY
-\left(C_\delta-\frac{B_0^2}{4\rho}\right)Z^2.
\]
This completes the proof.
\end{proof}

\subsection{Quadratic estimates for sign-changing source terms}
For source terms that may change sign, we choose the parameters
so that the term containing
\(\langle\nabla a,\nabla v\rangle\) in \eqref{eq:R} vanishes.
Throughout the next two lemmas, set
\begin{equation}\label{eq:changing-delta}
 \delta=\frac{\lambda}{m+q-1},\qquad 0<\lambda<1.
\end{equation}
Then \(\lambda-\delta(m+q-1)=0\), and \eqref{eq:R} gives
\[
R_{\lambda,\frac{\lambda}{m+q-1}}[a]
 =(m-1)v\Delta a+\left(\frac{m+q-1}{\lambda}-1\right)a_t.
\]
For the coefficients in \eqref{eq:coefficients}--\eqref{eq:coefficient-C},
let \(\theta\in\mathbb R\) be a parameter to be chosen.
It perturbs the coefficient of \(XZ\) from \(B_0\) to \(B_0+\theta\).
If \(C_\delta>0\), denote
\[
\alpha_\theta=A-\frac{(B_0+\theta)^2}{4C_\delta},\qquad
 \beta_\theta=d-\frac{B(B_0+\theta)}{2C_\delta},
\]
and
\[
\gamma=E-\frac{B^2}{4C_\delta}.
\]

\begin{lemma}\label{lem:changing-parameters}
Let \(n\geq1\), \(m>1\), and \(q>1\). There exists
\(\lambda\in(0,1)\) such that
\begin{equation}\label{eq:cancelled-feasibility}
C_\delta>0,\qquad \alpha_0>0,\qquad \gamma\geq0,
\end{equation}
and
\begin{equation}\label{eq:cancelled-mixed-feasibility}
\beta_0+2\sqrt{\alpha_0\gamma}>0
\end{equation}
if and only if \((n,m,q)\) satisfies \eqref{cond:sign-independent}.
\end{lemma}

\begin{proof}
Substituting \eqref{eq:changing-delta} into
\eqref{eq:coefficients}--\eqref{eq:coefficient-C} gives
\[
B=-\frac{4\lambda(1-\lambda)(m+q-1-\lambda)}{n(m+q-1)},\qquad B_0=q-m-
 \frac{2\lambda[2(m+q-1-\lambda)-n(m-1)]}{n(m+q-1)},
\]
and
\[
\begin{aligned}
C_\delta&=
 \frac{\lambda(m+q-1-\lambda)[2(m+q-1-\lambda)-n(m-1)]}
 {n(m+q-1)^2}.
\end{aligned}
\]
Since \(0<\lambda<1<m+q-1\), we have
\[
 C_\delta>0\quad\Longleftrightarrow\quad
 2(m+q-1-\lambda)>n(m-1).
\]
In each case below, we seek \(\lambda\in(0,1)\) satisfying this condition.
Moreover, we have
\[
 4C_\delta\alpha_0=4AC_\delta-B_0^2=
 \frac{4\lambda(q-1)[2(m+q-1-\lambda)-n(m-1)]}{n(m+q-1)}
 -(q-m)^2,
\]
\[
\begin{aligned}
\beta_\theta&=
 \frac{2(m+q-1)(1-\lambda)(q-m+\theta)}
 {2(m+q-1-\lambda)-n(m-1)},
\end{aligned}
\]
and
\[
\begin{aligned}
\gamma&=
 \frac{\lambda(m-1)(1-\lambda)[2(m+q-2)-n(m-1)]}
 {2(m+q-1-\lambda)-n(m-1)}.
\end{aligned}
\]

For fixed \(n\) and \(m\), denote
\[
\begin{aligned}
Q_1(q)
 &=\frac{2m-(n-2)(q-1)}{q-1}
 \bigl[2(q-1)^2+2m(q-1)-n(m-1)^2\bigr],
\end{aligned}
\]
and
\[
\begin{aligned}
Q_2(q)
 &=\frac{m+q-2}{q-1}
 \bigl[-n(q-m)^2+(8-n)(q-m)+2(4-n)(m-1)\bigr].
\end{aligned}
\]
The two functions \(Q_1\) and \(Q_2\) satisfy the following identity.
\begin{equation}\label{eq:cancelled-branch-match}
 Q_1(q)-2Q_2(q)
 =[2q-(n-2)(m-1)-4]^2.
\end{equation}

\medskip\noindent
\textbf{Case (1).} \(q>m\).
Under the condition \(C_\delta>0\), the formula for \(\beta_0\) gives
\(\beta_0>0\). Conditions
\eqref{eq:cancelled-feasibility}--\eqref{eq:cancelled-mixed-feasibility}
are therefore equivalent to
\[
q\geq1+\frac{(n-2)(m-1)}2,
\]
and
\[
\frac{4\lambda(q-1)[2(m+q-1-\lambda)-n(m-1)]}{n(m+q-1)}
 >(q-m)^2.
\]
The quadratic polynomial
\[
 \frac{8n(m+q-1)}{q-1}C_\delta\alpha_0=
 8\lambda[2q-(n-2)(m-1)-2\lambda]
 -\frac{2n(m+q-1)(q-m)^2}{q-1}
\]
attains its maximum at
\(\lambda=\frac{2q-(n-2)(m-1)}{4}\).
We distinguish two cases to determine when a choice of \(\lambda\)
gives \(\alpha_0>0\), using \(C_\delta>0\).

\medskip\noindent
\textbf{Case (1.1).}
\(1+\frac{(n-2)(m-1)}2\leq q<2+\frac{(n-2)(m-1)}2\).
Then \(0<\frac{2q-(n-2)(m-1)}{4}<1\), and direct substitution gives
\[
 \max_{0<\lambda<1}\frac{8n(m+q-1)}{q-1}C_\delta\alpha_0=Q_1(q).
\]
Hence there exists a
\(\lambda\in(0,1)\) satisfying
\eqref{eq:cancelled-feasibility}--\eqref{eq:cancelled-mixed-feasibility}
if and only if \(Q_1(q)>0\).

The bounds on \(q\) in Case (1.1) place the maximizing value of
\(\lambda\) in \((0,1)\). We still need to determine when
\(Q_1(q)>0\). By the definition of \(Q_1(q)\), we first establish
\[
 2(q-1)^2+2m(q-1)-n(m-1)^2>0
\]
under the assumptions of Case (1.1). Since \(q-1>0\), we then have
\(Q_1(q)>0\) if and only if \(2m-(n-2)(q-1)>0\).
For \(n\leq4\), this inequality follows from the bounds on \(q\)
in Case (1.1), whereas for \(n\geq5\) it is equivalent to
\(q<1+\frac{2m}{n-2}\).

For \(n\leq3\), we verify the positivity of the two factors in
\(Q_1(q)\) separately. First, it is easy to see that
\[
 2(q-1)^2+2m(q-1)-n(m-1)^2>0,
\]
since \(2(q-1)^2+2m(q-1)-n(m-1)^2\) is strictly increasing in
\(q\) for \(q\in(m,\infty)\) and equals
\((m-1)[(4-n)(m-1)+2]>0\) at \(q=m\).

Second, we show that \(\frac{2m-(n-2)(q-1)}{q-1}>0\).
For \(n\leq2\), we have \(2m-(n-2)(q-1)\geq2m>0\).
For \(n=3\), the upper bound \(q<\frac{m+3}{2}\) in Case (1.1) gives
\[
 2m-(n-2)(q-1)=2m-q+1>\frac{3m-1}{2}>0.
\]
Since \(q-1>0\), we obtain
\(\frac{2m-(n-2)(q-1)}{q-1}>0\).
Combining the positivity of the two factors, we obtain \(Q_1(q)>0\).

For \(n=4\), the conditions of Case (1.1), together with \(q>m\),
give \(m<q<m+1\), and
\[
 Q_1(q)=\frac{2(m+1-q)}{q-1}
 \bigl[2(q-1)^2+2m(q-1)-4(m-1)^2\bigr].
\]
The polynomial \(2(q-1)^2+2m(q-1)-4(m-1)^2\)
is strictly increasing in \(q\) for \(q\in(m,\infty)\) and equals \(2(m-1)>0\)
at \(q=m\). Hence, for \(m<q<m+1\),
\[
 Q_1(q)>\frac{4(m+1-q)(m-1)}{q-1}>0.
\]

For \(n\geq5\), we have
\(q\geq1+\frac{(n-2)(m-1)}{2}>m\).
At \(q=1+\frac{(n-2)(m-1)}{2}\),
\[
\begin{aligned}
 2(q-1)^2+2m(q-1)-n(m-1)^2
 &=(m-1)\left[n-2+\frac{n(n-4)(m-1)}2\right]>0.
\end{aligned}
\]
The polynomial \(2(q-1)^2+2m(q-1)-n(m-1)^2\)
is strictly increasing in \(q\) for \(q\in(m,\infty)\), so it is positive for
\(q\geq1+\frac{(n-2)(m-1)}{2}\).
Since \(q-1>0\), the definition of \(Q_1(q)\) shows that
\(Q_1(q)>0\) is equivalent to \(2m-(n-2)(q-1)>0\), namely
\(q<1+\frac{2m}{n-2}\). Moreover,
\[
 2+\frac{(n-2)(m-1)}2-\left(1+\frac{2m}{n-2}\right)
 =\frac{(n-4)[n(m-1)+2]}{2(n-2)}>0.
\]
Hence the admissible range in Case (1.1) is
\[
 1+\frac{(n-2)(m-1)}2\leq q<1+\frac{2m}{n-2}.
\]
Such a \(q\) exists if and only if \(1<m<1+\frac{4}{n(n-4)}\).

\medskip\noindent
\textbf{Case (1.2).} \(q\geq2+\frac{(n-2)(m-1)}{2}\).
Since \(\frac{2q-(n-2)(m-1)}{4}\geq1\), the quadratic polynomial
\(\frac{4n(m+q-1)C_\delta\alpha_0}{q-1}\) is strictly increasing in \(\lambda\)
for \(\lambda\in(0,1)\). Hence
\[
\begin{aligned}
 \sup_{0<\lambda<1}\frac{4n(m+q-1)}{q-1}C_\delta\alpha_0
 &=\lim_{\lambda\to1^-}\frac{4n(m+q-1)}{q-1}C_\delta\alpha_0\\
 &=8(q-1)-4(n-2)(m-1)-\frac{n(m+q-1)(q-m)^2}{q-1}
 =Q_2(q).
\end{aligned}
\]
Thus there exists a \(\lambda\in(0,1)\) satisfying
\eqref{eq:cancelled-feasibility}--\eqref{eq:cancelled-mixed-feasibility}
if and only if \(Q_2(q)>0\).
If \(Q_2(q)>0\), then
\(\lim_{\lambda\to1^-}4C_\delta\alpha_0=\frac{(q-1)Q_2(q)}{n(m+q-1)}>0\).
Hence one can choose \(\lambda\in(0,1)\) sufficiently close to \(1\)
so that \(\alpha_0>0\) and
\eqref{eq:cancelled-feasibility}--\eqref{eq:cancelled-mixed-feasibility} hold.

For \(n\leq3\), since \(\frac{m+q-2}{q-1}>0\), the condition
\(Q_2(q)>0\) is equivalent to
\[
 -n(q-m)^2+(8-n)(q-m)+2(4-n)(m-1)>0.
\]
For \(q>m\), solving the quadratic inequality gives
\[
 m<q<m+\frac{8-n+\sqrt{(8-n)^2+8n(4-n)(m-1)}}{2n}.
\]
The range \(m<q<2+\frac{(n-2)(m-1)}{2}\) has already been treated
in Case (1.1). It remains to consider
\(q\geq2+\frac{(n-2)(m-1)}{2}\), with \(q>m\).
It is easy to verify that
\[
 2+\frac{(n-2)(m-1)}2
 <m+\frac{8-n+\sqrt{(8-n)^2+8n(4-n)(m-1)}}{2n}.
\]
Combining the ranges obtained in Cases (1.1) and (1.2) and substituting \(n=1,2,3\)
into the upper bound, we obtain
\[
m<q<m+\frac{7+\sqrt{24m+25}}2\quad(n=1),\qquad m<q<m+\frac{3+\sqrt{8m+1}}2\quad(n=2),
\]
and
\[
 m<q<m+\frac{5+\sqrt{24m+1}}6\quad(n=3).
\]

For \(n=4\), we have \(q\geq m+1\), and hence
\[
 Q_2(q)=\frac{4(m+q-2)}{q-1}(q-m)(m+1-q)\leq0.
\]
Hence no \(q\geq m+1\) satisfies \(Q_2(q)>0\), including
\(q=m+1\), where \(Q_2(q)=0\).
Case (1.1) gives \(Q_1(q)>0\) for every \(m<q<m+1\).
Thus, for \(n=4\),
\eqref{eq:cancelled-feasibility}--\eqref{eq:cancelled-mixed-feasibility}
hold for some \(\lambda\in(0,1)\) if and only if \(m<q<m+1\).

For \(n\geq5\), we have
\[
 q\geq2+\frac{(n-2)(m-1)}2>1+\frac{2m}{n-2}.
\]
The definition of \(Q_1(q)\) and the positivity of
\(2(q-1)^2+2m(q-1)-n(m-1)^2\) established in Case (1.1)
give \(Q_1(q)<0\). By \eqref{eq:cancelled-branch-match},
\[
 Q_2(q)=\frac{Q_1(q)-[2q-(n-2)(m-1)-4]^2}{2}<0.
\]
Hence, for \(n\geq5\),
\eqref{eq:cancelled-feasibility}--\eqref{eq:cancelled-mixed-feasibility}
hold for some \(\lambda\in(0,1)\) precisely under the conditions
obtained in Case (1.1).

\medskip\noindent
\textbf{Case (2).} \(q=m\).
Then \(\beta_0=0\), and
\[
 \gamma=
 \frac{(4-n)\lambda(m-1)^2(1-\lambda)}
 {2(2m-1-\lambda)-n(m-1)}.
\]
For \(n\leq3\), every \(\lambda\in(0,1)\) gives
\(C_\delta,\alpha_0,\gamma>0\).
For \(n=4\), \(\gamma=0\), so
\eqref{eq:cancelled-mixed-feasibility} fails. For \(n>4\),
\(C_\delta>0\) would imply \(\gamma<0\).
Hence \eqref{eq:cancelled-feasibility}--\eqref{eq:cancelled-mixed-feasibility}
hold in this case exactly when \(n\leq3\).

\medskip\noindent
\textbf{Case (3).} \(1<q<m\).
Since \(\beta_0<0\), \eqref{eq:cancelled-feasibility}--\eqref{eq:cancelled-mixed-feasibility}
are equivalent to
\(C_\delta>0\), \(\gamma>0\), and
\(\alpha_0\gamma-\frac{\beta_0^2}{4}>0\).
Substitution gives
\[
\begin{aligned}
 &\alpha_0\gamma-\frac{\beta_0^2}{4}
 =\frac{(m+q-1)(1-\lambda)}
 {4(m+q-1-\lambda)[2(m+q-1-\lambda)-n(m-1)]}\\
 &\times\Bigl\{4(m-1)(q-1)[2(m+q-2)-n(m-1)]\lambda
 -(m+q-1)(q-m)^2[n(m-1)+2-2\lambda]\Bigr\}.
\end{aligned}
\]
Consequently, there exists a \(\lambda\in(0,1)\) such that
\(C_\delta>0\) and \(\alpha_0\gamma-\frac{\beta_0^2}{4}>0\) if and only if
\[
 4(q-1)[2(m+q-2)-n(m-1)]
 >n(m+q-1)(q-m)^2,
\]
or equivalently \(Q_2(q)>0\).
This inequality implies \(2(m+q-2)-n(m-1)>0\), and one may choose
\[
 \frac{(m+q-1)(q-m)^2[n(m-1)+2]}
 {4(m-1)(q-1)[2(m+q-2)-n(m-1)]+2(m+q-1)(q-m)^2}
 <\lambda<1.
\]
For \(n\geq4\),
\[
 2(m+q-2)-n(m-1)=2(q-m)+(4-n)(m-1)<0,
\]
so there is no admissible range.
For \(n\leq3\), using
\((q-m)^2+4(m-1)(q-1)=(m+q-2)^2\), we obtain
\[
\begin{aligned}
 &4(q-1)[2(m+q-2)-n(m-1)]-n(m+q-1)(q-m)^2\\
 &\quad=(m+q-2)\bigl[8(q-1)-n(m+q-2)-n(q-m)^2\bigr]\\
 &\quad=(m+q-2)\bigl[-n(q-m)^2+(8-n)(q-m)
             +2(4-n)(m-1)\bigr].
\end{aligned}
\]
Since \(m+q-2>0\), the required inequality is equivalent to
\[
 -n(q-m)^2+(8-n)(q-m)+2(4-n)(m-1)>0.
\]
Solving this inequality for \(1<q<m\), we obtain
\[
m+\frac{7-\sqrt{24m+25}}2<q<m\quad(n=1),\qquad m+\frac{3-\sqrt{8m+1}}2<q<m\quad(n=2),
\]
and
\[
 m+\frac{5-\sqrt{24m+1}}6<q<m\quad(n=3).
\]
This completes the proof.
\end{proof}

With Lemma~\ref{lem:changing-parameters}, we obtain the following result.

\begin{lemma}\label{lem:changing-H}
Suppose that \(X,Y\geq0\), \(Z\in\mathbb R\), and
\((n,m,q)\) satisfies \eqref{cond:sign-independent}.
There exist \(\lambda\in(0,1)\) and
\(c_1,c_2,c_3>0\), depending only on
\(n,m,q\), such that, with \(\delta\) given by
\eqref{eq:changing-delta}, for every \(\theta\) with
\(|\theta|\leq c_3\), we have
\begin{equation}\label{eq:changing-H-bound}
\begin{aligned}
 H_{\lambda,\delta}(X,Y,Z)
 &\leq-C_\delta W_\theta^2
       - c_1X^2- c_2XY-\theta XZ
 \leq- c_1X^2- c_2XY-\theta XZ,
\end{aligned}
\end{equation}
where
\[
 W_\theta=Z-\frac{(B_0+\theta)X+BY}{2C_\delta}.
\]
\end{lemma}

\begin{proof}
Choose \(\lambda\) by Lemma~\ref{lem:changing-parameters}.
Adding and subtracting \(\theta XZ\) in \eqref{eq:H} gives
\[
 H=-AX^2-dXY-EY^2
 +[(B_0+\theta)X+BY]Z-C_\delta Z^2-\theta XZ.
\]
Completing the square in \(Z\) gives the identity
\begin{equation}\label{eq:cancelled-square-identity}
 H=-C_\delta W_\theta^2
 -\alpha_\theta X^2-\beta_\theta XY-\gamma Y^2-\theta XZ.
\end{equation}
By \eqref{eq:cancelled-feasibility}--\eqref{eq:cancelled-mixed-feasibility}, choose
\(0<c_1<\alpha_0\) sufficiently small that
\[
 \beta_0+2\sqrt{(\alpha_0-c_1)\gamma}>0.
\]
By continuity in \(\theta\), we can choose \(c_3>0\) sufficiently small
and \(c_2>0\), independent of \(\theta\), such that, for
\(|\theta|\leq c_3\),
\[
\alpha_\theta>c_1,
\]
and
\[
\beta_\theta+2\sqrt{(\alpha_\theta-c_1)\gamma}
 \geq2c_2.
\]
For \(X,Y\geq0\),
\[
\begin{aligned}
 &\alpha_\theta X^2+\beta_\theta XY+\gamma Y^2
 - c_1X^2- c_2XY
 =
 \left(\sqrt{\alpha_\theta-c_1}X-\sqrt\gamma Y\right)^2\\
 &+\left[\beta_\theta-c_2
 +2\sqrt{(\alpha_\theta-c_1)\gamma}\right]XY
 \geq0.
\end{aligned}
\]
Together with \eqref{eq:cancelled-square-identity}, this proves
\eqref{eq:changing-H-bound}.
\end{proof}

\subsection{Derivation of a differential inequality}
We now derive the following important differential inequality for the Moser iteration.
To apply the bounds for \(H_{\lambda,\delta}\), write
\(G=G_{\lambda,\delta}\) and take
\[
 X=G,\qquad Y=\frac{|\nabla v|^2}{(m-1)v}
 =mu^{m-1}|\nabla\log u|^2,
\]
and
\[
 Z=a(x,t)u^{q-1}.
\]

\begin{proposition}\label{prop:changing-shift}
Let \(u\) be a positive smooth solution to \eqref{eq:main-source}
on \(Q_{R,T}\), with \(a\in C^{2,1}(Q_{R,T})\),
\(n\geq1\), \(m>1\), and \(\Ric\geq-Kg\).
Suppose that \(v\leq v_R^*\) for a constant \(v_R^*>0\), and that
\(n,m,q\) and \(a(x,t)\) satisfy one of the following conditions on \(Q_{R,T}\).
\begin{list}{}{\setlength{\leftmargin}{5.5em}\setlength{\labelwidth}{2.5em}%
\setlength{\labelsep}{0.5em}\setlength{\itemindent}{0pt}%
\setlength{\listparindent}{0pt}\setlength{\itemsep}{0pt}\setlength{\parsep}{0pt}}
\propositioncondition{cond:prop-low-q} \eqref{cond:nonnegative-low-q} holds and
\(a\) satisfies \eqref{eq:intro-fixed-coefficient-assumptions}.
\propositioncondition{cond:prop-high-q} \eqref{cond:nonnegative-high-q} holds and \(a\) satisfies
\eqref{eq:intro-fixed-coefficient-assumptions}.
\propositioncondition{cond:prop-negative} \eqref{cond:nonpositive-source} holds and
\(a\) satisfies \eqref{eq:intro-fixed-coefficient-assumptions}.
\propositioncondition{cond:prop-changing} \((n,m,q)\) satisfies \eqref{cond:sign-independent}
and \(a\) satisfies \eqref{eq:combined-coefficient-condition}.
\end{list}
In each case, there exist \(\lambda\in(0,1)\), \(\delta\ne0\), and positive constants
\(c_1,c_2,c_3\)
such that, on the subset of \(Q_{R,T}\) where \(G_{\lambda,\delta}>0\),
the function \(\Phi\) defined by
\begin{equation}\label{eq:source-Phi}
 \Phi=
 \begin{cases}
 G_{\lambda,\delta}-\dfrac{2\lambda K(m-1)v_R^*}{c_2}-E_1,
 &\text{under \eqref{cond:prop-low-q}, \eqref{cond:prop-high-q}, or \eqref{cond:prop-negative}},\\[6pt]
 G_{\lambda,\delta}-\dfrac{2\lambda K(m-1)v_R^*}{c_2}-E_2,
 &\text{under \eqref{cond:prop-changing}},
 \end{cases}
\end{equation}
satisfies, at every \((x,t)\in Q_{R,T}\) with \(\Phi(x,t)>0\),
\begin{equation}\label{eq:changing-shift-inequality}
 \Lop\Phi\leq-c_1\Phi^2-c_2Y\Phi
 +2m\langle\nabla\Phi,\nabla v\rangle.
\end{equation}
Here
\[
\begin{aligned}
E_1&=\left\{\frac{2[\lambda-\delta(m+q-1)]^2(m-1)v_R^*}{c_2c_3}
 +\sqrt{\frac{\delta^2(m-1)^2(v_R^*)^2+(1-\delta)^2}{c_1c_3}}\right\}K_1,
\end{aligned}
\]
and
\[
\begin{aligned}
E_2&=\frac{K_2}{c_3}\max\{\delta(m-1)v_R^*,1-\delta\}.
\end{aligned}
\]
The constants \(K_1,K_2\geq0\) are those in
\eqref{eq:intro-fixed-coefficient-assumptions} and
\eqref{eq:combined-coefficient-condition}.
The parameters \(\lambda,\delta\) and the positive constants
\(c_i\) depend only on \(n,m,q\) and the indicated case.
We have \(\delta>0\) under \eqref{cond:prop-low-q} or
\eqref{cond:prop-high-q}, and \(\delta<0\) under \eqref{cond:prop-negative}.
\end{proposition}
\begin{proof}
\textnormal{Case 1.} One of \eqref{cond:prop-low-q},
\eqref{cond:prop-high-q}, and \eqref{cond:prop-negative} holds.

By Lemmas~\ref{lem:positive-sublinear},
\ref{lem:positive-superlinear-W}, and~\ref{lem:negative-source-bound},
choose \(\lambda,\delta\) and \(c_1,c_2,c_3>0\) so that
\[
 H\leq-c_1X^2-c_2XY-c_3Z^2.
\]

At points where \(\Phi>0\),
\eqref{eq:source-Phi} ensures \(X=G>0\).
Thus \eqref{eq:bochner} gives
\[
\begin{aligned}
 \Lop G\leq{}&-c_1G^2-c_2GY-c_3Z^2
 +2\lambda K(m-1)v_R^*Y
 +2m\langle\nabla G,\nabla v\rangle
 -\delta u^{q-1}R_{\lambda,\delta}[a].
\end{aligned}
\]
Recall from \eqref{eq:R} that
\[
\begin{aligned}
R_{\lambda,\delta}[a]
={}&(m-1)v\Delta a+\frac{1-\delta}{\delta}a_t
-\frac{2[\lambda-\delta(m+q-1)]}{\delta}
  \langle\nabla v,\nabla a\rangle.
\end{aligned}
\]
Using \eqref{eq:intro-fixed-coefficient-assumptions} and
\(|\nabla v|^2=(m-1)vY\), we apply Young's inequality to obtain
\[
\begin{aligned}
&2|\lambda-\delta(m+q-1)|u^{q-1}
       |\langle\nabla a,\nabla v\rangle|
 \leq
 2|\lambda-\delta(m+q-1)|\sqrt{K_1}\,|Z|
       \sqrt{(m-1)vY}\\
 &\qquad\leq\frac{c_3}{2}Z^2
 +\frac{2[\lambda-\delta(m+q-1)]^2(m-1)v_R^*}{c_3}K_1Y,\\
 &|\delta|(m-1)vu^{q-1}|\Delta a|
 \leq|\delta|(m-1)v_R^*K_1|Z|
 \leq\frac{c_3}{4}Z^2
 +\frac{\delta^2(m-1)^2(v_R^*)^2}{c_3}K_1^2,
\end{aligned}
\]
and
\[
\begin{aligned}
|1-\delta|u^{q-1}|a_t|
 \leq|1-\delta|K_1|Z|
 \leq\frac{c_3}{4}Z^2+\frac{(1-\delta)^2}{c_3}K_1^2.
\end{aligned}
\]
The same inequalities hold at \(a=0\), since
\eqref{eq:intro-fixed-coefficient-assumptions} forces all three
derivatives to vanish there.
Consequently,
\[
\begin{aligned}
 \Lop G\leq{}&-c_1G^2-c_2GY+2m\langle\nabla G,\nabla v\rangle\\
 &+\left\{2\lambda K(m-1)v_R^*
 +\frac{2[\lambda-\delta(m+q-1)]^2(m-1)v_R^*}{c_3}K_1\right\}Y\\
 &+\frac{\delta^2(m-1)^2(v_R^*)^2+(1-\delta)^2}{c_3}K_1^2.
\end{aligned}
\]
Denote \(\widehat E_1=\frac{2\lambda K(m-1)v_R^*}{c_2}+E_1\), so that
\(G=\Phi+\widehat E_1\). By the definition of \(\widehat E_1\),
\[
\begin{aligned}
c_2\widehat E_1&\geq2\lambda K(m-1)v_R^*
 +\frac{2[\lambda-\delta(m+q-1)]^2(m-1)v_R^*}{c_3}K_1,
\end{aligned}
\]
and
\[
\begin{aligned}
c_1\widehat E_1^2&\geq
 \frac{\delta^2(m-1)^2(v_R^*)^2+(1-\delta)^2}{c_3}K_1^2.
\end{aligned}
\]
If \(\Phi>0\), substituting \(G=\Phi+\widehat E_1\) gives
\[
\begin{aligned}
 \Lop\Phi
 &\leq-c_1(\Phi+\widehat E_1)^2+c_1\widehat E_1^2
      -c_2Y(\Phi+\widehat E_1)
 +c_2\widehat E_1Y+2m\langle\nabla\Phi,\nabla v\rangle
 \\
 &\leq-c_1\Phi^2-c_2Y\Phi+2m\langle\nabla\Phi,\nabla v\rangle.
\end{aligned}
\]
This proves \eqref{eq:changing-shift-inequality} in Case 1.

\medskip\noindent
\textnormal{Case 2.} Condition \eqref{cond:prop-changing} holds.

Choose \(\lambda,\delta,c_1,c_2,c_3\)
as in Lemma~\ref{lem:changing-H}. With
\(\delta=\frac{\lambda}{m+q-1}\in(0,1)\), \eqref{eq:R} gives
\[
 R_{\lambda,\delta}[a]
 =(m-1)v\Delta a+\frac{1-\delta}{\delta}a_t,
\]
and hence
\[
 -\delta u^{q-1}R_{\lambda,\delta}[a]
 =-u^{q-1}\bigl[\delta(m-1)v\Delta a+(1-\delta)a_t\bigr].
\]
We estimate this term at each point according to
\eqref{eq:combined-coefficient-condition}.

\noindent\textnormal{Case 2.1.} Condition
\eqref{cond:coefficient-both-nonnegative} holds. Since
\(0<\delta<1\) and \(v>0\), we have
\[
 -\delta u^{q-1}R_{\lambda,\delta}[a]\leq0.
\]

\noindent\textnormal{Case 2.2.} Condition
\eqref{cond:coefficient-negative-time} holds. Since
\(\Delta a\geq0\) and \(Z=au^{q-1}\), we obtain
\[
 -\delta u^{q-1}R_{\lambda,\delta}[a]
 \leq(1-\delta)u^{q-1}|a_t|
 \leq(1-\delta)K_2|Z|.
\]

\noindent\textnormal{Case 2.3.} Condition
\eqref{cond:coefficient-negative-laplacian} holds. Using
\(a_t\geq0\) and \(v\leq v_R^*\), we obtain
\[
 -\delta u^{q-1}R_{\lambda,\delta}[a]
 \leq\delta(m-1)v_R^*u^{q-1}|\Delta a|
 \leq\delta(m-1)v_R^*K_2|Z|.
\]

\noindent\textnormal{Case 2.4.} Condition
\eqref{cond:coefficient-both-negative} holds. In this case,
\(|\Delta a|+|a_t|=-\Delta a-a_t\leq K_2|a|\), and hence
\[
\begin{aligned}
 -\delta u^{q-1}R_{\lambda,\delta}[a]
 &\leq u^{q-1}\bigl[\delta(m-1)v_R^*|\Delta a|+(1-\delta)|a_t|\bigr]\\
 &\leq u^{q-1}\max\{\delta(m-1)v_R^*,1-\delta\}
                 (|\Delta a|+|a_t|)\\
 &\leq K_2\max\{\delta(m-1)v_R^*,1-\delta\}|Z|.
\end{aligned}
\]
Thus, in all four cases of condition \eqref{eq:combined-coefficient-condition},
\[
 -\delta u^{q-1}R_{\lambda,\delta}[a]\leq c_3E_2|Z|.
\]
At each point where \(G>0\), take \(\theta=c_3\operatorname{sgn}Z\)
in \eqref{eq:changing-H-bound}, with \(\operatorname{sgn}0=0\).
Since \eqref{eq:changing-H-bound} holds for every \(\theta\) with \(|\theta|\leq c_3\),
with \(c_1,c_2\) independent of \(\theta\), the choices
\(\theta=\pm c_3\) are allowed. We therefore obtain
\[
 H_{\lambda,\delta}(G,Y,Z)\leq-c_1G^2-c_2GY-c_3G|Z|.
\]
Combining these inequalities with \eqref{eq:bochner}, we obtain
\[
\begin{aligned}
 \Lop G\leq{}&-c_1G^2-c_2GY-c_3(G-E_2)|Z|
 +2m\langle\nabla G,\nabla v\rangle
 +2\lambda K(m-1)v_R^*Y.
\end{aligned}
\]
Denote
\[
 \widehat E_2=\frac{2\lambda K(m-1)v_R^*}{c_2}+E_2.
\]
If \(\Phi>0\), then \(G=\Phi+\widehat E_2>0\),
\(\widehat E_2\geq E_2\), and \(\nabla G=\nabla\Phi\). Consequently,
\[
\begin{aligned}
 \Lop\Phi
 &\leq-c_1\Phi^2-c_2Y\Phi
 -2c_1\widehat E_2\Phi-c_1\widehat E_2^2-c_2E_2Y
 -c_3(\Phi+\widehat E_2-E_2)|Z|
 +2m\langle\nabla\Phi,\nabla v\rangle\\
 &\leq-c_1\Phi^2- c_2Y\Phi
 +2m\langle\nabla\Phi,\nabla v\rangle.
\end{aligned}
\]
This proves \eqref{eq:changing-shift-inequality} in Case 2.
\end{proof}

\begin{remark}\label{rem:favorable-coefficient-shift}
Under \eqref{cond:sign-independent}, take
\(\delta=\frac{\lambda}{m+q-1}\). If
\(R_{\lambda,\delta}[a]\geq0\), then
\(-\delta u^{q-1}R_{\lambda,\delta}[a]\leq0\).
The proof of Case 2 therefore gives
\eqref{eq:changing-shift-inequality} with \(E_2=0\), without
assuming \eqref{eq:combined-coefficient-condition}.
The same iteration used to prove
Theorem~\ref{thm:intro-changing-sign-local} then gives
\eqref{eq:intro-changing-local} with the term
\(K_2\) omitted.
\end{remark}

\section{Moser iteration}\label{sec:moser-local}
We use Proposition~\ref{prop:changing-shift} to prove the local estimates.
The argument consists of an energy estimate, an initial integral bound,
and an iteration on subsets of \(Q_{2R,R^2}\). We then derive the Liouville
consequences by letting the radius tend to infinity.

\subsection{Energy and Sobolev estimates}
Denote \(B_R=B(o,R)\), \(I=(t_0-T,t_0]\), and
\(Q_{R,T}=B_R\times I\), and assume \(0<v_{*,R}\leq v\leq v_R^*\)
on \(Q_{R,T}\). In the iteration on subsets of \(Q_{2R,R^2}\),
we retain the bounds \(v_{*,R},v_R^*\) from \eqref{eq:intro-common-assumptions}
on every smaller domain.
It suffices to estimate \(\Phi\) on the region where \(\Phi>0\),
since the desired upper bound already holds where \(\Phi\leq0\).
In the integrals below, we extend the restriction to \(\{\Phi>0\}\)
by zero and continue to write \(\Phi\) for this extension.
Proposition~\ref{prop:changing-shift} then gives, in the weak sense,
\[
 \partial_t\Phi\leq\operatorname{div}((m-1)v\nabla\Phi)
 +(m+1)\langle\nabla v,\nabla\Phi\rangle
 -c_1\Phi^2- c_2Y\Phi.
\]

Choose cutoff functions \(\psi\) and \(\mu\) satisfying
\[
\left\{\begin{aligned}
 &\psi\in C_c^\infty(B_R),\qquad 0\leq\psi\leq1,\\
 &\mu\in C^1([t_0-T,t_0]),\qquad 0\leq\mu\leq1,\\
 &\mu(t_0-T)=0.
\end{aligned}\right.
\]
For \(p\geq1\), multiply by \(\mu\psi^2\Phi^p\) and integrate
over \(B_R\times(t_0-T,\sigma)\), where \(\sigma\in I\), to obtain
\[
\begin{aligned}
 &\int_{t_0-T}^{\sigma}\int_{B_R}\mu\psi^2\Phi^p\partial_t\Phi\,dV_g\,dt
 \leq\int_{t_0-T}^{\sigma}\int_{B_R}
 \mu\psi^2\Phi^p\operatorname{div}((m-1)v\nabla\Phi)\,dV_g\,dt\\
 &\quad+\int_{t_0-T}^{\sigma}\int_{B_R}\mu\psi^2\Phi^p
 \bigl[(m+1)\langle\nabla v,\nabla\Phi\rangle
 -c_1\Phi^2- c_2Y\Phi\bigr]\,dV_g\,dt.
\end{aligned}
\]
Integration by parts gives
\[
\begin{aligned}
 &\frac{\mu(\sigma)}{p+1}\int_{B_R}\psi^2\Phi(x,\sigma)^{p+1}\,dV_g
 +p\int_{t_0-T}^{\sigma}\int_{B_R}
 (m-1)v\mu\psi^2\Phi^{p-1}|\nabla\Phi|^2\,dV_g\,dt\\
 &\quad+\int_{t_0-T}^{\sigma}\int_{B_R}
 \mu\psi^2(c_1\Phi^{p+2}+ c_2Y\Phi^{p+1})\,dV_g\,dt\\
 &\leq\int_{t_0-T}^{\sigma}\int_{B_R}
 \left[\frac{\mu'}{p+1}\psi^2\Phi^{p+1}
 -2(m-1)v\mu\psi\Phi^p\langle\nabla\psi,\nabla\Phi\rangle\right]\,dV_g\,dt\\
 &\quad+(m+1)\int_{t_0-T}^{\sigma}\int_{B_R}
 \mu\psi^2\Phi^p\langle\nabla v,\nabla\Phi\rangle\,dV_g\,dt.
\end{aligned}
\]
By Young's inequality, the two gradient terms satisfy
\[
\begin{aligned}
2(m-1)v\mu\psi\Phi^p|\nabla\Phi|\,|\nabla\psi|
 &\leq\frac p2(m-1)v\mu\psi^2\Phi^{p-1}|\nabla\Phi|^2
 +\frac{2(m-1)v}{p}\mu\Phi^{p+1}|\nabla\psi|^2,
\end{aligned}
\]
and
\[
\begin{aligned}
(m+1)\mu\psi^2\Phi^p|\nabla v|\,|\nabla\Phi|
 &\leq\frac p4(m-1)v\mu\psi^2\Phi^{p-1}|\nabla\Phi|^2
 +\frac{(m+1)^2}{p}\mu\psi^2Y\Phi^{p+1}.
\end{aligned}
\]
Choose \(p\geq\max\{2,1+\frac{(m+1)^2}{c_2}\}\). Then
\begin{equation}\label{eq:moser-energy-basic}
\begin{aligned}
 &\frac{\mu(\sigma)}{p+1}\int_{B_R}\psi^2\Phi(x,\sigma)^{p+1}\,dV_g\\
 &\quad+\frac p4\int_{t_0-T}^{\sigma}\int_{B_R}
 (m-1)v_{*,R}\mu\psi^2\Phi^{p-1}|\nabla\Phi|^2\,dV_g\,dt
 +c_1\int_{t_0-T}^{\sigma}\int_{B_R}
 \mu\psi^2\Phi^{p+2}\,dV_g\,dt\\
 &\leq\frac1{p+1}\int_{t_0-T}^{\sigma}\int_{B_R}
 |\mu'|\psi^2\Phi^{p+1}\,dV_g\,dt
 +\frac{2(m-1)v_R^*}{p}\int_{t_0-T}^{\sigma}\int_{B_R}
 \mu|\nabla\psi|^2\Phi^{p+1}\,dV_g\,dt.
\end{aligned}
\end{equation}
The following Sobolev inequality is important in the Moser iteration.
\begin{theorem}[Saloff-Coste, {\cite{SaloffCoste1992}}]
\label{thm:local-sobolev}
Let \((M^n,g)\) be a complete Riemannian manifold with
\(\Ric\geq-Kg\), where \(K\geq0\).
For \(n\geq3\), there exists \(c(n)>0\), depending only on \(n\),
such that, for every geodesic ball \(B(o,2R)\subset M\) and
\(h\in C_c^\infty(B(o,2R))\),
\[
 \left(\int_{B(o,2R)}|h|^{2\nu}\,dV_g\right)^{\frac{1}{\nu}}
 \leq e^{c(n)(1+\sqrt K R)}R^2V_R^{-\frac{2}{n}}
 \int_{B(o,2R)}(|\nabla h|^2+R^{-2}h^2)\,dV_g,
\]
where \(\nu=\frac{n}{n-2}\) and \(V_R=\vol(B(o,2R))\).
For \(n\leq2\), the inequality holds with \(n\) replaced by any fixed \(n'>2\).
\end{theorem}

With \(N\) defined in \eqref{eq:effective-dimension}, denote
\[
\widehat\nu=\frac{N}{N-2},\qquad
\chi=\frac{2\widehat\nu-1}{\widehat\nu}=\frac{N+2}{N}.
\]
Then Theorem~\ref{thm:local-sobolev} gives, for every \(n\geq1\),
\[
 \left(\int_{B(o,2R)}|h|^{2\widehat\nu}\,dV_g\right)^{\frac{1}{\widehat\nu}}
 \leq e^{c(n)(1+\sqrt K R)}R^2V_R^{-\frac{2}{N}}
 \int_{B(o,2R)}(|\nabla h|^2+R^{-2}h^2)\,dV_g.
\]
We next rewrite the gradient term to use the Sobolev
inequality. Multiply \eqref{eq:moser-energy-basic} by \(p+1\) and use
\[
\begin{aligned}
 |\nabla(\psi\Phi^{\frac{p+1}{2}})|^2
 &=\Phi^{p+1}|\nabla\psi|^2
 +(p+1)\psi\Phi^p\langle\nabla\psi,\nabla\Phi\rangle
 +\frac{(p+1)^2}{4}\psi^2\Phi^{p-1}|\nabla\Phi|^2\\
 &\leq2\Phi^{p+1}|\nabla\psi|^2
 +\frac{(p+1)^2}{2}\psi^2\Phi^{p-1}|\nabla\Phi|^2.
\end{aligned}
\]
Since \(p\geq2\), we have
\(\frac{2(p+1)}p(m-1)v_R^*+\frac p{p+1}(m-1)v_{*,R}
\leq4(m-1)v_R^*\), and hence
\begin{equation}\label{eq:moser-energy-32}
\begin{aligned}
 &\mu(\sigma)\int_{B_R}\psi^2\Phi(x,\sigma)^{p+1}\,dV_g
 +\frac{(m-1)v_{*,R}}{4}\int_{t_0-T}^{\sigma}\int_{B_R}
 \mu|\nabla(\psi\Phi^{\frac{p+1}{2}})|^2\,dV_g\,dt\\
 &\quad+c_1(p+1)\int_{t_0-T}^{\sigma}\int_{B_R}
 \mu\psi^2\Phi^{p+2}\,dV_g\,dt\\
 &\leq\int_{t_0-T}^{\sigma}\int_{B_R}
 \bigl[|\mu'|\psi^2+4(m-1)v_R^*\mu|\nabla\psi|^2\bigr]
 \Phi^{p+1}\,dV_g\,dt.
\end{aligned}
\end{equation}
This is the energy estimate corresponding to \cite[(32)]{MR4887175}.
We now apply it on \(Q_{\tau'}\) in the local iteration.

For the local iteration, consider \(Q_{2R,R^2}\),
and, for \(0<\tau<\tau'<1\), denote
\[
I_\tau=(t_0-\tau R^2,t_0],\qquad
 I_{\tau'}=(t_0-\tau'R^2,t_0],
\]
and
\[
Q_\tau=B(o,2R)\times I_\tau.
\]
Choose cutoff functions \(\psi\) and \(\mu\) satisfying
\[
\left\{\begin{aligned}
 &\psi\in C_c^\infty(B(o,2R)),\qquad 0\leq\psi\leq1,\\
 &\mu\in C^1([t_0-\tau'R^2,t_0]),\qquad 0\leq\mu\leq1,\\
 &\mu(t_0-\tau'R^2)=0.
\end{aligned}\right.
\]
Applying \eqref{eq:moser-energy-32} on \(Q_{\tau'}\), for every
\(\sigma\in I_{\tau'}\), gives
\[
\begin{aligned}
 &\mu(\sigma)\int_{B(o,2R)}\psi^2\Phi(x,\sigma)^{p+1}\,dV_g
 +\frac{(m-1)v_{*,R}}{4}\int_{t_0-\tau'R^2}^{\sigma}\int_{B(o,2R)}
 \mu|\nabla(\psi\Phi^{\frac{p+1}{2}})|^2\,dV_g\,dt\\
 &\quad+c_1(p+1)\int_{t_0-\tau'R^2}^{\sigma}\int_{B(o,2R)}
 \mu\psi^2\Phi^{p+2}\,dV_g\,dt\\
 &\leq\int_{I_{\tau'}}\int_{B(o,2R)}
 \bigl[|\mu'|\psi^2+4(m-1)v_R^*\mu|\nabla\psi|^2\bigr]
 \Phi^{p+1}\,dV_g\,dt.
\end{aligned}
\]
To bound
\(\mu(\sigma)\int_{B(o,2R)}\psi^2\Phi(x,\sigma)^{p+1}\,dV_g\)
uniformly in \(\sigma\), we first discard the nonnegative terms containing
\(\Phi^{p+2}\) and \(|\nabla(\psi\Phi^{\frac{p+1}{2}})|^2\).
Taking \(\sigma=t_0\) and dropping the term containing
\(\Phi(x,t_0)^{p+1}\)
instead bounds the sum of these two nonnegative integrals with their
respective coefficients. Taking the supremum in \(\sigma\) and
averaging the two bounds, we obtain
\begin{equation}\label{eq:moser-energy}
\begin{aligned}
 &\frac12\sup_{t\in I_{\tau'}}\mu(t)\int_{B(o,2R)}\psi^2\Phi^{p+1}\,dV_g
 +\frac{(m-1)v_{*,R}}{8}\int_{I_{\tau'}}\int_{B(o,2R)}
 \mu|\nabla(\psi\Phi^{\frac{p+1}{2}})|^2\,dV_g\,dt\\
 &\quad+\frac{c_1(p+1)}2\int_{I_{\tau'}}\int_{B(o,2R)}
 \mu\psi^2\Phi^{p+2}\,dV_g\,dt\\
 &\leq\int_{I_{\tau'}}\int_{B(o,2R)}
 \bigl[|\mu'|\psi^2+4(m-1)v_R^*\mu|\nabla\psi|^2\bigr]
 \Phi^{p+1}\,dV_g\,dt.
\end{aligned}
\end{equation}
Taking \(h=\sqrt\mu\,\psi\Phi^{\frac{p+1}{2}}\) in
Theorem~\ref{thm:local-sobolev} and applying H\"older's inequality, we obtain
\[
\begin{aligned}
 &\int_{I_{\tau'}}\int_{B(o,2R)}
 \mu^\chi\psi^{2\chi}\Phi^{(p+1)\chi}\,dV_g\,dt
 \leq e^{c(n)(1+\sqrt K R)}R^2V_R^{-\frac{2}{N}}
 \left(\sup_{t\in I_{\tau'}}\mu(t)\int_{B(o,2R)}
 \psi^2\Phi^{p+1}\,dV_g\right)^{\frac{2}{N}}\\
 &\quad\times\left[
 \int_{I_{\tau'}}\int_{B(o,2R)}
 \mu|\nabla(\psi\Phi^{\frac{p+1}{2}})|^2\,dV_g\,dt
 +\sup_{t\in I_{\tau'}}\mu(t)\int_{B(o,2R)}\psi^2\Phi^{p+1}\,dV_g
 \right],
\end{aligned}
\]
where \(|I_{\tau'}|\leq R^2\) controls the zeroth-order integral.
Combining this with \eqref{eq:moser-energy} yields
\begin{equation}\label{eq:moser-sobolev}
\begin{aligned}
 &\left(\int_{I_{\tau'}}\int_{B(o,2R)}
 \mu^\chi\psi^{2\chi}\Phi^{(p+1)\chi}\,dV_g\,dt\right)^{\frac{1}{\chi}}\\
 &\leq C e^{\frac{c(n)(1+\sqrt K R)}{\chi}}R^{\frac{2}{\chi}}V_R^{-\frac{2}{N\chi}}
 \int_{I_{\tau'}}\int_{B(o,2R)}
 \Bigl\{\bigl[|\mu'|\psi^2+4(m-1)v_R^*\mu|\nabla\psi|^2\bigr]\Phi^{p+1}\\
 &\hspace{40mm}-\frac{c_1(p+1)}2
 \mu\psi^2\Phi^{p+2}\Bigr\}\,dV_g\,dt.
\end{aligned}
\end{equation}
The constant \(C=C(n,m,v_{*,R})\) is uniform for
\(p\geq\max\{2,1+\frac{(m+1)^2}{c_2}\}\).
\subsection{An initial integral bound}
The negative higher-power term in \eqref{eq:moser-sobolev} provides
an initial bound that is independent of \(\Phi\).
We retain this term in the following lemma.

\begin{lemma}\label{lem:moser-initial}
Assume the hypotheses of Theorem~\ref{thm:intro-fixed-sign-local}
or Theorem~\ref{thm:intro-changing-sign-local} on
\(Q_{2R,R^2}\).
Choose \(c_0\geq\max\{2,1+\frac{(m+1)^2}{c_2},c(n)\}\)
depending only on \(n,m,q,v_{*,R},v_R^*\) and the indicated source-term case, and denote
\[
p_0=c_0(1+2\sqrt K R),
\]
and
\[
p_1=\chi(p_0+1).
\]
For \(0<\tau<\tau'<1\), denote
\(R_1=R+\frac{(\tau'-\tau)R}{2}\).
Then \(\Phi\in L^{p_1}(B(o,R_1)\times I_\tau)\), with
\[
 \|\Phi\|_{L^{p_1}(B(o,R_1)\times I_\tau)}
 \leq\frac{Cp_0}{(\tau'-\tau)^3R^2}(R^2V_R)^{\frac{1}{p_1}}.
\]
Here \(C\) depends only on \(n,m,c_1,v_{*,R},v_R^*\).
\end{lemma}
\begin{proof}
The choice of \(c_0\) ensures
\(p_0\geq\max\{2,1+\frac{(m+1)^2}{c_2}\}\).
Choose cutoff functions \(\xi\) and \(\rho\) satisfying
\[
\left\{\begin{aligned}
 &\xi\in C_c^\infty(B(o,2R)),\qquad 0\leq\xi\leq1,\\
 &\xi=1\quad\text{on }B(o,R_1),\\
 &|\nabla\xi|\leq\frac{C}{(\tau'-\tau)R},
\end{aligned}\right.
\]
and
\[
\left\{\begin{aligned}
 &\rho\in C^1([t_0-\tau'R^2,t_0]),\qquad 0\leq\rho\leq1,\\
 &\rho(t_0-\tau'R^2)=0,\qquad \rho=1\quad\text{on }I_\tau,\\
 &|\rho'|\leq\frac{C}{(\tau'-\tau)R^2}.
\end{aligned}\right.
\]
In \eqref{eq:moser-sobolev}, take \(p=p_0\),
\(\psi=\xi^{p_0+2}\), and \(\mu=\rho^{p_0+2}\). Then
\[
\begin{aligned}
 |\mu'|\psi^2+\mu|\nabla\psi|^2
 &=(p_0+2)\rho^{p_0+1}|\rho'|\xi^{2(p_0+2)}
 +(p_0+2)^2\rho^{p_0+2}\xi^{2(p_0+1)}|\nabla\xi|^2\\
 &\leq\frac{Cp_0^2}{(\tau'-\tau)^2R^2}\rho^{p_0+1}\xi^{2(p_0+1)}
 =\frac{Cp_0^2}{(\tau'-\tau)^2R^2}(\mu\psi^2)^{\frac{p_0+1}{p_0+2}}.
\end{aligned}
\]
Young's inequality with conjugate exponents
\(\frac{p_0+2}{p_0+1}\) and \(p_0+2\) gives
\[
\begin{aligned}
 \bigl[|\mu'|\psi^2+4(m-1)v_R^*\mu|\nabla\psi|^2\bigr]\Phi^{p_0+1}
 &\leq\frac{Cp_0^2(\mu\psi^2\Phi^{p_0+2})^{\frac{p_0+1}{p_0+2}}}
 {(\tau'-\tau)^2R^2}\\
 &\leq\frac{c_1(p_0+1)}2\mu\psi^2\Phi^{p_0+2}
 +\frac{C^{p_0+2}p_0^{p_0+3}}{((\tau'-\tau)R)^{2(p_0+2)}}.
\end{aligned}
\]
Substituting into \eqref{eq:moser-sobolev} gives
\[
 \left(\int_{I_\tau}\int_{B(o,R_1)}\Phi^{p_1}\,dV_g\,dt\right)^{\frac{1}{\chi}}
 \leq\frac{C^{p_0+3}e^{\frac{c(n)(1+\sqrt K R)}{\chi}}p_0^{p_0+3}}
 {(\tau'-\tau)^{2(p_0+2)}R^{2(p_0+1)}}(R^2V_R)^{\frac{1}{\chi}}.
\]
Raising both sides to the power \(\frac{1}{p_0+1}\) gives
\[
 \|\Phi\|_{L^{p_1}(B(o,R_1)\times I_\tau)}
 \leq\frac{Cp_0}{(\tau'-\tau)^3R^2}(R^2V_R)^{\frac{1}{p_1}}.
\]
This completes the proof.
\end{proof}

\subsection{Proofs of the local gradient estimates}
\begin{proof}[Proof of Theorems~\ref{thm:intro-fixed-sign-local}
and~\ref{thm:intro-changing-sign-local}]
Starting from the bound in Lemma~\ref{lem:moser-initial}, we apply
the following integral estimate repeatedly to obtain the supremum estimate.
Dropping the negative term in \eqref{eq:moser-sobolev} gives
\begin{equation}\label{eq:moser-iteration-step}
\begin{aligned}
 &\left(\int_{I_{\tau'}}\int_{B(o,2R)}
 \mu^\chi\psi^{2\chi}\Phi^{(p+1)\chi}\,dV_g\,dt\right)^{\frac{1}{\chi}}\\
 &\leq C e^{\frac{c(n)(1+\sqrt K R)}{\chi}}R^{\frac{2}{\chi}}V_R^{-\frac{2}{N\chi}}
 \int_{I_{\tau'}}\int_{B(o,2R)}
 (|\mu'|\psi^2+\mu|\nabla\psi|^2)\Phi^{p+1}\,dV_g\,dt.
\end{aligned}
\end{equation}
Fix \(0<\tau<\tau'<1\). Apply Lemma~\ref{lem:moser-initial}
with \(\frac{\tau+\tau'}{2}\) in place of \(\tau\).
For \(k\geq1\), denote
\[
\tau_k=\tau+\frac{\tau'-\tau}{2^k},\qquad
 R_k=R+\frac{(\tau'-\tau)R}{2^{k+1}},
\]
and
\[
Q_k=B(o,R_k)\times I_{\tau_k}.
\]
Since \(R_k-R_{k+1}=\frac{(\tau'-\tau)R}{2^{k+2}}\) and
\(\tau_k-\tau_{k+1}=\frac{\tau'-\tau}{2^{k+1}}\),
we can choose cutoff functions \(\psi_k\) and \(\mu_k\) satisfying
\[
\left\{\begin{aligned}
 &\psi_k\in C_c^\infty(B(o,R_k)),\qquad 0\leq\psi_k\leq1,\\
 &\psi_k=1\quad\text{on }B(o,R_{k+1}),\\
 &|\nabla\psi_k|\leq\frac{C2^k}{(\tau'-\tau)R},
\end{aligned}\right.
\]
and
\[
\left\{\begin{aligned}
 &\mu_k\in C^1(({-\infty},t_0]),\qquad 0\leq\mu_k\leq1,\\
 &\mu_k=0\quad\text{for }t\leq t_0-\tau_kR^2,\\
 &\mu_k=1\quad\text{on }I_{\tau_{k+1}},\\
 &|\mu_k'|\leq\frac{C2^k}{(\tau'-\tau)R^2}.
\end{aligned}\right.
\]
In particular, since \(0<\tau'-\tau<1\),
\[
 |\nabla\psi_k|^2+|\mu_k'|
 \leq\frac{C4^k}{(\tau'-\tau)^2R^2}.
\]
Apply \eqref{eq:moser-iteration-step} with
\(\tau'=\tau_k\), \(\mu=\mu_k\), \(\psi=\psi_k\), and \(p=p_k-1\), where
\(p_{k+1}=\chi p_k\), so that \(p_k=p_1\chi^{k-1}\).
Since \(\mu_k=\psi_k=1\) on \(Q_{k+1}\), we obtain
\[
\begin{aligned}
 &\left(\int_{Q_{k+1}}\Phi^{p_{k+1}}\,dV_g\,dt\right)^{\frac{1}{\chi}}
 \leq\left(\int_{Q_k}\mu_k^\chi\psi_k^{2\chi}
 \Phi^{p_k\chi}\,dV_g\,dt\right)^{\frac{1}{\chi}}\\
 &\leq Ce^{\frac{c(n)(1+\sqrt K R)}{\chi}}R^{\frac{2}{\chi}}V_R^{-\frac{2}{N\chi}}
 \int_{Q_k}(|\mu_k'|\psi_k^2+\mu_k|\nabla\psi_k|^2)
 \Phi^{p_k}\,dV_g\,dt\\
 &\leq\frac{Ce^{\frac{c(n)(1+\sqrt K R)}{\chi}}4^k}{(\tau'-\tau)^2}
 R^{\frac{2}{\chi}-2}V_R^{-\frac{2}{N\chi}}
 \int_{Q_k}\Phi^{p_k}\,dV_g\,dt.
\end{aligned}
\]
Since \(\chi=\frac{N+2}{N}\), we have
\[
 R^{\frac{2}{\chi}-2}V_R^{-\frac{2}{N\chi}}=(R^2V_R)^{\frac{1}{\chi}-1}.
\]
Raising both sides to the power \(\frac{1}{p_k}\) and using \(p_{k+1}=\chi p_k\), we obtain
\[
 \|\Phi\|_{L^{p_{k+1}}(Q_{k+1})}
 \leq\left(\frac{Ce^{\frac{c(n)(1+\sqrt K R)}{\chi}}4^k}{(\tau'-\tau)^2}\right)^{\frac{1}{p_k}}
 (R^2V_R)^{\frac{1}{p_{k+1}}-\frac{1}{p_k}}\|\Phi\|_{L^{p_k}(Q_k)}.
\]
Multiplying by \((R^2V_R)^{-\frac{1}{p_{k+1}}}\) and using
\(e^{\frac{c(n)(1+\sqrt K R)}{\chi}}\leq e^{c(n)(1+\sqrt K R)}\), we obtain
\[
 (R^2V_R)^{-\frac{1}{p_{k+1}}}\|\Phi\|_{L^{p_{k+1}}(Q_{k+1})}
 \leq\left(\frac{Ce^{c(n)(1+\sqrt K R)}4^k}{(\tau'-\tau)^2}\right)^{\frac{1}{p_k}}
 (R^2V_R)^{-\frac{1}{p_k}}\|\Phi\|_{L^{p_k}(Q_k)}.
\]
Using \(\sum_{k=1}^{\infty}p_k^{-1}=\frac{\chi}{p_1(\chi-1)}\),
\(\sum_{k=1}^{\infty}\frac{k}{p_k}=\frac{\chi^2}{p_1(\chi-1)^2}\), and
\(\frac{1+\sqrt K R}{p_1}\leq\frac{1}{\chi c_0}\), we iterate to obtain
\[
\|\Phi\|_{L^\infty(B(o,R)\times I_\tau)}
 \leq C(\tau'-\tau)^{-\frac{N}{p_0+1}}
 (R^2V_R)^{-\frac{1}{p_1}}\|\Phi\|_{L^{p_1}(Q_1)}
\leq\frac{Cp_0}{(\tau'-\tau)^{3+N}R^2}.
\]
Since \(p_0=c_0(1+2\sqrt K R)\), we obtain the required bound for \(\Phi\).
The constant \(C\) is independent of \(\tau'\). Fixing \(0<\tau<1\)
and letting \(\tau'\to1^-\), we obtain
\[
 \|\Phi\|_{L^\infty(B(o,R)\times I_\tau)}
 \leq\frac{C(1+\sqrt K R)}{(1-\tau)^{3+N}R^2}.
\]
By the definition of \(\Phi\) in \eqref{eq:source-Phi}, we then obtain
\eqref{eq:intro-fixed-local} and \eqref{eq:intro-changing-local}
for \(G_{\lambda,\delta}\), completing the proof.
\end{proof}

\section{Applications}\label{sec:applications}
We first let \(R\to\infty\) in the local gradient estimates to prove
Corollaries~\ref{cor:fixed-sign-global} and~\ref{cor:changing-sign-global}.
We then apply the global estimates to prove the Liouville theorems in
Corollaries~\ref{cor:intro-liouville} and~\ref{cor:variable-liouville}.

\begin{proof}[Proof of Corollaries~\ref{cor:fixed-sign-global}
and~\ref{cor:changing-sign-global}]
Fix \((x,t)\in M\times(-\infty,T_0)\) and \(\tau=\frac{1}{2}\).
For every \(R>0\), the region \(B(x,2R)\times(t-R^2,t]\)
is contained in \(M\times(-\infty,T_0)\), and we may choose
\(\varepsilon>0\) with \(t+\varepsilon<T_0\).
The uniform bounds \eqref{eq:global-v-bounds} allow us to take
\(v_{*,R}=v_*\) and \(v_R^*=v^*\).
Theorems~\ref{thm:intro-fixed-sign-local} and
\ref{thm:intro-changing-sign-local} therefore give
\eqref{eq:intro-fixed-local} and \eqref{eq:intro-changing-local},
respectively, with constants independent of \(R\) and \((x,t)\).
Since
\[
\frac{1+\sqrt K R}{(1-\tau)^{3+N}R^2}
=2^{3+N}\left(\frac1{R^2}+\frac{\sqrt K}{R}\right)\longrightarrow0
\quad\text{as }R\to\infty,
\]
we obtain \eqref{eq:fixed-sign-global} and \eqref{eq:changing-sign-global}.
Under \eqref{eq:favorable-R},
Remark~\ref{rem:favorable-coefficient-shift} gives
\eqref{eq:intro-changing-local} without the \(K_2\) term.
Letting \(R\to\infty\) then gives \eqref{eq:favorable-global}.
\end{proof}

\begin{remark}
The bounds \(v_*,v^*\) in \eqref{eq:global-v-bounds} are uniform on
\(M\times(-\infty,T_0)\).
Bounds on each \(Q_{R,T}\), defined in \eqref{eq:space-time-domains},
whose lower and upper constants depend on \(R\) or \(T\), do not by
themselves give constants independent of \(R\) in the local estimates.
The proof of Corollaries~\ref{cor:fixed-sign-global} and
\ref{cor:changing-sign-global} uses the uniform global bounds when
passing to the limit \(R\to\infty\).
\end{remark}

\begin{proof}[Proof of Corollary~\ref{cor:intro-liouville}]
Suppose, to the contrary, that a positive smooth ancient solution
\(u\) satisfying the stated uniform bounds exists.
Recall that \(a(x,t)\equiv a_0\), where \(a_0\) is a nonzero constant.
Applying Corollary~\ref{cor:fixed-sign-global} with \(K=K_1=0\) gives
\[
G_{\lambda,\delta}\leq0,
\]
which, by the definition of \(G_{\lambda,\delta}\) in \eqref{eq:G}, implies
\[
\partial_t\log u\geq\lambda Y+\delta a_0u^{q-1}.
\]
Since \(a_0\ne0\), the fixed-sign choice satisfies
\(\delta a_0>0\). The uniform positive lower and finite upper
bounds for \(v\) give a constant \(c>0\) such that
\(\delta a_0u^{q-1}\geq c\). Integration from \(t-L\) to \(t\)
gives \(\log u(x,t)-\log u(x,t-L)\geq cL\), contradicting
the same uniform bounds as \(L\to\infty\).
\end{proof}

\begin{proof}[Proof of Corollary~\ref{cor:variable-liouville}]
\textbf{(i)} Suppose, to the contrary, that a positive smooth solution
satisfying the stated uniform bounds and \eqref{eq:favorable-R} exists.
Applying \eqref{eq:favorable-global} in
Corollary~\ref{cor:changing-sign-global} with \(K=0\) gives
\[
G_{\lambda,\delta}\leq0,
\]
which, by the definition of \(G_{\lambda,\delta}\) in \eqref{eq:G}, implies
\begin{equation}\label{eq:liouville-log-inequality}
\partial_t\log u\geq\lambda Y+\delta a u^{q-1}.
\end{equation}
Under \eqref{cond:sign-independent}, \(q>1\) and \(\delta>0\).
Using \(Y\geq0\) in \eqref{eq:liouville-log-inequality} and
multiplying by \((1-q)u^{1-q}<0\), we obtain
\begin{equation}\label{eq:liouville-power-inequality}
\partial_t(u^{1-q})\leq-(q-1)\delta a.
\end{equation}
At the point \(x_0\) in \eqref{eq:liouville-integral-condition},
integrating \eqref{eq:liouville-power-inequality} from \(T_1\) to \(s<T_0\) gives
\[
 0<u(x_0,s)^{1-q}
 \leq u(x_0,T_1)^{1-q}
 -(q-1)\delta\int_{T_1}^{s}a(x_0,t)\,dt.
\]
By \eqref{eq:liouville-integral-condition}, for some \(s<T_0\),
\[
 u(x_0,T_1)^{1-q}
 -(q-1)\delta\int_{T_1}^{s}a(x_0,t)\,dt<0.
\]
This contradicts \(u(x_0,s)^{1-q}>0\) and proves the first assertion.

\medskip\noindent
\textbf{(ii)} Suppose that a positive smooth solution satisfying the stated
bounds exists on \(M\times(-\infty,T_0)\), where
\(T_0\in\mathbb R\cup\{+\infty\}\). By \eqref{eq:liouville-spatial-laplacian},
\(R_{\lambda,\delta}[a]=(m-1)v\Delta a\geq0\), so
\eqref{eq:favorable-global} with \(K=0\) gives \eqref{eq:liouville-power-inequality}
as in \textbf{(i)}. Choose \(y_0\) with \(a(y_0)>0\) by
\eqref{eq:liouville-spatial-positive}. For fixed \(t<T_0\), integrating
\eqref{eq:liouville-power-inequality} at \(y_0\) from \(s<t\) to \(t\) gives
\[
 u(y_0,s)^{1-q}\geq u(y_0,t)^{1-q}+(q-1)\delta a(y_0)(t-s).
\]
As \(s\to-\infty\), the right-hand side tends to infinity, whereas
\(v\geq v_*>0\) and \eqref{eq:v} bound \(u^{1-q}\) from above.
This proves nonexistence for both finite \(T_0\) and \(T_0=+\infty\).
Finally, a positive solution \(w\) to \(\Delta w^m+a(x)w^q=0\) with
the stated bounds would give an eternal solution \(u(x,t)=w(x)\) with
the same bounds, since \(u_t-\Delta u^m=-\Delta w^m=a(x)u^q\).
\end{proof}

\begin{remark}\label{rem:eternal-forward-integration}
In the constant coefficient case of Corollary~\ref{cor:intro-liouville}, if \(q>1\), the global estimate \(G_{\lambda,\delta}\leq0\) with
\(\delta a_0>0\) suffices to exclude positive eternal solutions without
any further lower bound on \(v\). Indeed, \eqref{eq:G} gives
\(u^{-q}u_t\geq\delta a_0\). As in the proof of
\cite[Corollary~1.8]{SongWu2026}, fix \(x\in M\) and \(t_1\in\mathbb R\).
Integration in time gives, for every \(t>t_1\),
\[
 0<u(x,t)^{1-q}
 \leq u(x,t_1)^{1-q}-(q-1)\delta a_0(t-t_1).
\]
The right-hand side becomes negative for sufficiently large \(t\).
\end{remark}

\section*{Declarations}

\begin{itemize}
	\item{Ethical approval:} Ethical approval is not applicable to this article as no human or
	animal studies were conducted.
	\item{Data availability statement:} Data sharing is not applicable to this article as no new data were
	created or analyzed in this study.
	\item{Materials availability statement:} Materials sharing is not applicable to this article.
	\item{Competing interests:} The authors declare that they have no competing interests.
	\item{Use of artificial intelligence:} The authors declare that they did not use any AI to derive the
	mathematical results in this article.
\end{itemize}

\end{document}